\documentclass[11pt,a4paper,reqno]{amsart}
\usepackage[T1]{fontenc}
\usepackage{lmodern,amssymb,mathtools,needspace}
\usepackage[expansion=false]{microtype}
\usepackage[a4paper,textwidth=156mm,textheight=238mm,centering,headsep=7mm]{geometry}
\usepackage{tikz}
\usepackage[unicode,hidelinks,bookmarksnumbered]{hyperref}
\hypersetup{
  pdftitle={Wulff Variations and Facet Weights for Mean Projected p-Capacity as p Tends to One},
  pdfauthor={Rubin Zhang, Ning Zhang, and Baocheng Zhu},
  pdfsubject={Convex geometry and nonlinear potential theory},
  pdfkeywords={Mean projected p-capacity, Wulff variation, area measures, facet weights, Christoffel--Minkowski problem}
}

\newcommand{\doititle}[2]{\href{https://doi.org/#1}{#2}}
\newcommand{\arxivref}[1]{\href{https://arxiv.org/abs/#1}{arXiv:#1}}
\allowdisplaybreaks[1]
\numberwithin{equation}{section}
\newtheorem{theorem}{Theorem}[section]
\newtheorem{lemma}[theorem]{Lemma}
\newtheorem{proposition}[theorem]{Proposition}
\newtheorem{corollary}[theorem]{Corollary}
\theoremstyle{definition}
\newtheorem{example}[theorem]{Example}
\newtheorem{remark}[theorem]{Remark}
\newcommand{\R}{\mathbb R}
\newcommand{\Sn}{\mathbb S^{n-1}}
\newcommand{\HH}{\mathcal H}
\newcommand{\F}{\mathsf F}
\newcommand{\Faces}{\mathcal F}
\newcommand{\E}{\mathcal E}
\newcommand{\K}{\mathcal K}
\newcommand{\M}{\mathcal M}
\newcommand{\MC}{\mathcal C}
\newcommand{\LL}{\mathcal L}
\newcommand{\Flag}{\mathbf D}
\newcommand{\CP}{\MC_{p,k}}
\newcommand{\ck}{C_{n,k}}
\newcommand{\bk}{b_{n,k}}
\newcommand{\TV}{\mathrm{TV}}
\newcommand{\wto}{\rightharpoonup}
\DeclareMathOperator{\pcap}{Cap}
\DeclareMathOperator{\Gr}{Gr}
\DeclareMathOperator{\vol}{vol}
\DeclareMathOperator{\lin}{lin}
\DeclareMathOperator{\ri}{relint}
\DeclareMathOperator{\supp}{supp}
\DeclareMathOperator{\dist}{dist}
\DeclareMathOperator{\sgn}{sgn}
\DeclareMathOperator{\conv}{conv}
\DeclareMathOperator{\tr}{tr}
\DeclareMathOperator{\ext}{ext}
\DeclareMathOperator{\diver}{div}
\DeclareMathOperator{\Lip}{Lip}

\begin{document}
\title[Wulff variations and facet weights]{%
Wulff Variations and Facet Weights\\
	for Mean Projected $p$-Capacity as $p\downarrow 1$}

\author{Rubin Zhang}
\address{School of Mathematics and Statistics, Huazhong University of Science and
Technology, 1037 Luoyu Road, Wuhan, Hubei 430074, China\newline
Department of Mathematical and Statistical Sciences, University of Alberta,
Edmonton AB, T6G 2G1, Canada}
\email{\href{mailto:rbzhang3@163.com}{rbzhang3@163.com}}

\author[Ning Zhang]{Ning Zhang$^{*}$}
\address{School of Mathematics and Statistics, Huazhong University of Science and
Technology, 1037 Luoyu Road, Wuhan, Hubei 430074, China}
\email{\href{mailto:nzhang2@hust.edu.cn}{nzhang2@hust.edu.cn}}

\author{Baocheng Zhu}
\address{School of Mathematics and Statistics, Shaanxi Normal University,
Xi'an, 710119, China}
\email{\href{mailto:bczhu@snnu.edu.cn}{bczhu@snnu.edu.cn}}
\thanks{$^{*}$Ning Zhang is the corresponding author
(\href{mailto:nzhang2@hust.edu.cn}{\texttt{nzhang2@hust.edu.cn}}).}


\begin{abstract}
As $p\downarrow1$, the normalized mean of the exterior $p$-capacities of
the $(k+2)$-dimensional projections of a convex body in $\R^n$ tends to
the Steiner coefficient of degree $k+1$. We prove that the Wulff
difference quotients converge jointly if and only if this coefficient
has a two-sided Wulff derivative. The body, perturbation, exponent and
step may vary at independent rates. For tangential perturbations the
Alexandrov--Xi formula expresses the limit as an integral against the
$k$th area measure.

On a polytope, joint convergence holds precisely when the positively
homogeneous extension of the perturbation is linear on every normal
cone of dimension at most $n-k$. At fixed $p$ the threshold is $n-k-1$.
For $k+2<n$, the endpoint area measure and the limits obtained by direct
averaging and random flag lifting are pairwise mutually singular on
each fixed polytope. All three agree on tangential perturbations.
We characterize the weak limits of the lifts under polyhedral approximation
for any prescribed sequence of exponents tending to one. With facet
normals fixed, every admissible weight vector is attainable on every
polytope if and only if $n-k\leq 3$. We also compute the logarithmic
and linear corrections to mean projected capacity on polytopes and
to facet weights on simple polytopes.
\end{abstract}
\maketitle

\section{Introduction}\label{sec:intro}
Exterior $p$-capacity tends to surface area as $p\downarrow1$.
On a polytope the capacitary variation measure is concentrated at the
facet normals. The variation of surface area involves entire arcs joining
adjacent normals. The values of a continuous perturbation at the normals
do not determine its integral over these arcs. When do the Wulff quotients
converge to the derivative of surface area, even as the body and the
perturbation vary with $p$?

Averaging over projections raises this question for each intermediate
Steiner coefficient. By Kubota's formula the normalized mean surface area
of the $(k+2)$-dimensional projections is the coefficient of degree $k+1$.
For fixed $p$ the variation measure of mean projected capacity is
absolutely continuous with respect to the area measure of order $k+1$.
The Alexandrov--Xi formula at the endpoint involves the area measure of
order $k$. On polytopes this change of order accounts for the two
differentiability thresholds.

\subsection{Mean projected capacity and the Alexandrov--Xi variation formula}
Fix $n\ge3$. Unless stated otherwise, bodies and polytopes have nonempty interior
in their ambient space. We use the notation
\[
 1\le k\le n-2,\quad s=k+1,\quad d=k+2,\quad 1<p<2,\quad
 \delta=p-1,\quad q=d-p=s-\delta.
\]
Write $B^m$ for the unit ball in $\R^m$, $\kappa_m$ for its volume and $B=B^n$.
For a nonempty compact convex set $K$, let $h_K$ denote its support function
and $K_D=K|D$ its orthogonal projection onto $D$. With invariant probability
measures on Grassmannians and flag manifolds, put
\begin{equation}\label{eq:functionals}
 \begin{aligned}
 J_k(K)&=[t^{n-s}]\vol_n(K+tB),\\
 \CP(K)&=\ck\int_{\Gr(n,d)}\pcap_p(K_D)\,dD,
 &\ck&=\frac{n!\kappa_n}{d!(n-s)!\kappa_d}.
 \end{aligned}
\end{equation}
Here $\pcap_p$ is variational capacity in the projection space and $\CP$
is the \emph{mean projected $p$-capacity}. The normalization
in~\eqref{eq:functionals} gives $J_k(K)=\ck\int S(K_D)\,dD$, where $S$
denotes surface area in the $d$-dimensional Steiner formula. Then
$\CP(K)\to J_k(K)$ uniformly on sets in a fixed ball (Lemma~\ref{lemma:scalar}).

On $\Sn=\partial B$ write $I_\alpha(L)=\int h_L\,d\alpha$. For a full-dimensional convex body $K$ the Minkowski first variations satisfy
\[
 \left.\frac d{dt}\right|_{t=0^+}J_k(K+tL)=I_{\Theta_k(K)}(L),\qquad
 \left.\frac d{dt}\right|_{t=0^+}\CP(K+tL)=I_{\rho_p(K)}(L).
\]
The first measure is $\Theta_k(K)=\bk S_k(K,\cdot)$, where $\bk=\binom{n-1}k$.
The second, $\rho_p(K)$, averages the capacitary variation measures of the projections.

Extend each $f\in C(\Sn)$ by positive homogeneity of degree one. For $x\in\partial K$ set
$N_K(x)=\{u:x\cdot u=h_K(u)\}$. For $0\le j\le n-1$ we use the spaces of Xi \cite[(1.4)]{Xi},
\begin{equation}\label{eq:spaces}
 \F_j(K)=\{f\in C(\Sn): f|_{N_K(x)}\text{ is linear whenever }\dim N_K(x)\le n-j\}.
\end{equation}
The linear functional may depend on $x$. Thus $\F_0(K)\subseteq\cdots\subseteq\F_{n-1}(K)=C(\Sn)$.
Translate $K$ so that $0\in\operatorname{int}K$. For small $|t|$ put
\[
 K_t^f=[h_K+tf]=\{x:x\cdot u\le h_K(u)+tf(u)\ \text{for all }u\in\Sn\}.
\]
In both one-sided derivatives $D_f^\pm$ we divide by the signed step $t$.
We write $D_f$ when the two values agree. Xi's extension of Alexandrov's
volume formula \cite[Theorem~A, (1.5)]{Xi} yields the
\emph{Alexandrov--Xi variation formula} for $J_k$,
\begin{equation}\label{eq:Alexandrov-Xi}
 D_fJ_k(K)=\int_{\Sn}f\,d\Theta_k(K),\qquad f\in\F_k(K).
\end{equation}
The factor $\frac sn\binom ns=\bk$ comes from varying the $s$ copies of $K$
in $\binom ns V_n(K[s],B[n-s])$. We use all directions on the sphere for
full-dimensional bodies. For lower-dimensional sets Xi restricts the defining directions.

For $k=n-2$ we have $\ck=1$, $\CP=\pcap_p$, $J_k=S$ and $\Theta_k=(n-1)S_{n-2}$.
Our earlier endpoint identity \cite[Definition~5.4 and Theorem~5.9(ii)]{ZZZ}
requires $h_K+tf$ to be a support function for both signs of $t$ near zero.
Subadditivity for both signs forces $f$ to be linear on every normal cone.
In~\eqref{eq:Alexandrov-Xi} the defining function need not be sublinear.

For $P=[-1,1]^3$, add to $h_P$ a signed version of the minimum
in \cite[Section~9.4]{DHK} and set
\[
 f(u)=h_P(u)+\sgn(u_1)\min_{1\le i\le3}|u_i|.
\]
For $t\ne0$ put $g=h_P+tf$ and $v_i=\sgn(t)e_i$. Then
$g(\sum_i v_i)-\sum_i g(v_i)=|t|$. On each ridge cone one coordinate
vanishes, so $f=h_P$ there. Hence~\eqref{eq:Alexandrov-Xi} gives
$D_f S(P)=2S(P)=48$, as does interpolation at the facet normals
\cite[Theorem~4.6]{ZZZ}. Do the capacity quotients tend to $48$?

\subsection{Joint limits and the selection of facet weights}
The direct average $\rho_p$ assigns mass to the normals of the projections.
To obtain the lift $\lambda_p$, we split this mass among normals of the
original body. For a polytope $P$, write
\[
 P=P(h)=\{x:x\cdot u_i\le h_i,\ 1\le i\le N\}
\]
with one inequality per facet and outer unit normals $u_i$. Along a
uniform flag $D_d\subset\cdots\subset D_n=\R^n$, almost surely each
facet normal of $P|D_m$, $m<n$, lies inside a ridge cone of $P|D_{m+1}$.
Its two positive conical coordinates split its mass between the adjacent
normals. Iteration and averaging give $\lambda_p(P)$ on the $u_i$.
Its weights form the gradient of $h\mapsto\CP(P(h))$ wherever this map
is differentiable. For $d=n$ the flag is trivial and $\lambda_p=\rho_p$.

Write $\alpha\preceq\beta$ for finite measures if $I_\alpha(L)\le I_\beta(L)$
for every nonempty compact convex $L$. Polar sections extend $\lambda_p$
to general convex bodies (Section~\ref{sub:polar-lift}), with
$\rho_p(K)\preceq\lambda_p(K)$ and $I_{\rho_p(K)}(K)=I_{\lambda_p(K)}(K)$.
For $\dim K\ge s$ define the endpoint class
\begin{equation}\label{eq:admissible}
 \E_k(K)=\{\mu\ge0:\Theta_k(K)\preceq\mu,\ I_\mu(K)=sJ_k(K)\}.
\end{equation}
We call the equality in~\eqref{eq:admissible} the \emph{contact condition}. Let $W(P)$
be the set of weight vectors of measures in $\E_k(P)$ carried by the facet normals.
We identify such vectors with the corresponding atomic measures.

\begin{theorem}\label{theorem:tangential}
Let $K$ be a convex body and let $f\in C(\Sn)$.
\begin{enumerate}
\item For $f\in\F_{k+1}(K)$ and $1<p<2$,
\begin{equation}\label{eq:fixed-p}
 D_f\CP(K)=\int f\,d\rho_p(K)=\int f\,d\lambda_p(K).
\end{equation}
\item If $f\in\F_k(K)$, then $D_f\CP(K)\to D_fJ_k(K)$ as $p\downarrow1$.
More generally, for such $f$, suppose convex bodies $K_i\to K$ in Hausdorff
distance, $f_i\in C(\Sn)$ converge uniformly to $f$, $p_i\to1^+$ and
$t_i\to0$ with $t_i\ne0$. Then
\begin{equation}\label{eq:joint}
 \lim_{i\to\infty}\frac{\MC_{p_i,k}([h_{K_i}+t_if_i])-\MC_{p_i,k}(K_i)}{t_i}
 =\int f\,d\Theta_k(K).
\end{equation}
\item For a polytope $P$ and each fixed $p$, $D_f\CP(P)$ exists if and only if
$f\in\F_{k+1}(P)$. At the endpoint the following conditions are equivalent.
\begin{enumerate}
\item $f\in\F_k(P)$.
\item $D_fJ_k(P)$ exists.
\item $\lim_{p\downarrow1}D_f^\pm\CP(P)=D_f^\pm J_k(P)$ for both signs.
\end{enumerate}
\end{enumerate}
\end{theorem}

With Euclidean balls as reference bodies, the equivalence of (a) and
(b) in part~(3) follows from Dare, Hug and Kiderlen
\cite[Theorem~9.1 and Example~9.5]{DHK}. The capacity assertions in
part~(3) identify the fixed-$p$ class $\F_{k+1}(P)$ and determine when
both one-sided derivatives pass to the limit.

The approximating speeds $f_i$ in~\eqref{eq:joint} need not be tangential
to $K_i$. Uniform secant bounds let us pass to the limit at fixed steps
before sending the steps to zero. Formula~\eqref{eq:Alexandrov-Xi}
identifies the common slope. For $d=n$, \cite[Theorem~5.2]{CNSXYZ} also
gives~\eqref{eq:fixed-p} for continuous speeds at fixed $p$.

For any convex body $K$ and $f\in C(\Sn)$, Corollary~\ref{corollary:unique-speed} gives
\[
 \begin{aligned}
 &\eqref{eq:joint}\ \text{holds for every such sequence}\\
 &\quad\Longleftrightarrow\ D_fJ_k(K)\ \text{exists}\\
 &\quad\Longleftrightarrow\ \int f\,d\mu\ \text{is independent of }\mu\in\E_k(K).
 \end{aligned}
\]
This class can strictly contain $\F_k(K)$ (Example~\ref{example:singularities}).
For the three-dimensional cube the quotient tends to $48$. With $k=1$ and
the same perturbation of the first three coordinates of the four-dimensional
cube, the fixed-$p$ derivatives tend to $48\pi$, strictly between the two
one-sided slopes of $J_1$ (Example~\ref{example:four-cube}).

Write $\|\cdot\|_{\TV}$ for the total variation norm and recall that $\delta=p-1$.

\begin{theorem}\label{theorem:selection}
For every full-dimensional polytope $P$ there are measures $\rho_*(P)$ and $\M(P)$ such that
\begin{equation}\label{eq:tv-rate}
 \|\rho_p(P)-\rho_*(P)\|_{\TV}+\|\lambda_p(P)-\M(P)\|_{\TV}=o_P(\sqrt\delta).
\end{equation}
They satisfy
\[
 \Theta_k(P)\preceq\rho_*(P)\preceq\M(P),\qquad \M(P)\in\ri W(P).
\]
The three ordered measures agree on $h_P$. Both $\rho_p(P)$ and $\rho_*(P)$
are equivalent to $S_{k+1}(P,\cdot)$. For $n>d$ the three ordered measures
are pairwise mutually singular with strictly increasing masses.
For $n=d$ we have $\rho_*(P)=\M(P)$.
\end{theorem}
For $n>d$, $\Theta_k(P),\rho_*(P),\M(P)$ are concentrated on the relative
interiors of the normal cones of $k$-faces, $(k+1)$-faces and facets,
respectively. All three give~\eqref{eq:Alexandrov-Xi} on $\F_k(P)$.
The direct limit $\rho_*$ is homogeneous of degree $k$. For $n>d$ its
density on each normal patch of a $(k+1)$-face has a logarithmic term
at the boundary. We call $\M(P)$ the \emph{projected Moser measure},
following Moser's $p$-harmonic approximation of inverse mean curvature
flow \cite{Moser}.

The flag construction specifies how to split the mass on each cone.
For unit normals the half-angle factors also follow from row sums of
the volume Hessian in \cite{Izmestiev}. For flag representations of
mixed volumes see \cite{HRW}. On a simple polytope the conical coordinates
are unique. With $\sigma_P=S_k(P,\cdot)/\|S_k(P,\cdot)\|_{\TV}$ and the
weights $\beta_i$ of Hu and Xiong \cite[(1.5), Lemma~3.3]{HuXiong}, we obtain
\[
 \M(P)=\frac{sJ_k(P)}{I_{\sigma_P}(P)}\sum_i\beta_i\delta_{u_i}.
\]
For the corresponding decomposition of mixed area measures on simple
polytopes, see also \cite[Section~5.2]{DHK}.
On nonsimplicial cones the splitting selected by random flags determines
the gaps in~\eqref{eq:strict-gaps}.

Moving the facet planes can give a different derivative from a Wulff
perturbation with the same facet values (Proposition~\ref{proposition:traces}
and Example~\ref{example:constant-cube}). Let $I(F)$ index the facets
containing $F$. A velocity $z\in\R^N$ is compatible at $F$ if some $x_F$
satisfies $z_i=x_F\cdot u_i$ for all $i\in I(F)$. Write $D_z^\pm$ for the
derivatives along $P(h+tz)$ with signed denominator $t$.

\begin{theorem}\label{theorem:support-motion}
For each $p$, the two derivatives of $\CP$ agree exactly when $z$ is compatible at every $(k+1)$-face.
The criterion for $J_k$ is compatibility at every $k$-face. In the latter case differentiation commutes
with $p\downarrow1$. Otherwise
\begin{equation}\label{eq:strict-gaps}
 D_z^+J_k(P)<\lim_{p\downarrow1}D_z^+\CP(P)\le z\cdot\M(P)
 \le\lim_{p\downarrow1}D_z^-\CP(P)<D_z^-J_k(P).
\end{equation}
Both middle inequalities are strict unless $z$ is compatible at every $(k+1)$-face, in which case both are equalities.
\end{theorem}
Each outer gap in~\eqref{eq:strict-gaps} is the length of the interval
of one-sided quotient limits as $p$ and $t$ vary together.
Theorem~\ref{theorem:quotient-limits} gives the corresponding
intervals for Wulff perturbations.

\subsection{Recovery and the weak Christoffel--Minkowski problem}
Proposition~\ref{proposition:characterization} identifies~\eqref{eq:admissible}
with the minimizing property in \cite[(3.6)--(3.7)]{Xi}. For $\mu\in\E_k(K)$,
$\mu/\bk$ satisfies Xi's weak equation \cite[(1.11)]{Xi} on $\F_k(K)$.
The converse fails (Example~\ref{example:weak-only}). Mussnig and Ulivelli
\cite[Section~3.1]{MU} obtained the normalized maximization principle
and uniqueness up to translation used in Proposition~\ref{proposition:inverse}.

In \cite[Theorem~5.16]{ZZZ} we chose the exponents after fixing a
polyhedral approximation with convergent Moser measures. The exterior
capacity results in \cite[(6.1), Theorems~6.6, 7.3 and~7.6]{ZZZ} also allow a
prescribed sequence $p_j\to1^+$ in $(1,2)$ and a balanced measure $\mu$
with spanning support. The solutions of $\nu_{p_j}(K_j)=\mu$ converge
after Steiner point normalization. At each order $k$ we can prescribe
the exponents and control the facet normals while recovering the same
datum by flag lifts and projected Moser measures.

\begin{theorem}\label{theorem:recovery}
Fix a compact convex set $K$ with $\dim K\ge s$ and any $p_j\in(1,2)$ tending to one. For a finite positive
measure $\mu$ the following are equivalent.
\begin{enumerate}
\item $\mu\in\E_k(K)$.
\item There are full-dimensional polytopes $P_j\to K$ with $\lambda_{p_j}(P_j)\wto\mu$.
\item Such polytopes can be chosen with every $n$ distinct facet normals linearly independent and with
$\M(P_j)\wto\mu$ as well.
\end{enumerate}
If $K=P$ is a full-dimensional polytope and $\mu\in W(P)$, the polytopes in \textup{(3)} may have
exactly as many facets as $P$, with corresponding normals tending to those of $P$.
\end{theorem}
For $d<n$ and full-dimensional $K$, direct averages have only nonatomic
limits along $P_j\to K$, $p_j\to1^+$ (Theorem~\ref{theorem:bounds}).

For a polytope $P$, all splittings of $\rho_*(P)$ among incident facet
normals form a polytope $A_*\subset\ri W(P)$. The limiting right and left
derivatives in direction $z$ are the minimum and maximum of $w\mapsto z\cdot w$
on $A_*$. With fixed normals exactly one point in the relative interior
of each nonempty face of $A_*$ is attainable (Theorem~\ref{theorem:faces}).
For $n-k\le3$ we can prescribe any member of $W(P)$ exactly as $\lambda_p(P_p)$
for $p$ close to one, with $P_p\to P$ and normals fixed. For each pair
$(n,k)$ with $n-k\ge4$, Proposition~\ref{proposition:disconnected} gives
an example with disconnected attainable set.

\subsection{Quantitative asymptotics}
The first correction to the scalar limit depends on a boundary layer whose
width varies along each facet. For a facet $F$ of a $d$-polytope $Q$,
let $g_F$ be the positive variational solution of
\[
 -\Delta_F g_F=1/g_F\quad\text{in }\ri F,\qquad g_F\in H_0^1(\ri F).
\]
Write $\Faces_j(Q)$ for the family of $j$-faces of $Q$. Define
\[
 c_0=\sqrt{2/\pi},\qquad \LL(Q)=\sum_{F\in\Faces_{d-1}(Q)}\int_F\log\frac{c_0}{g_F}\,d\HH^{d-1},
 \qquad \LL_k(P)=\ck\int_{\Gr(n,d)}\LL(P_D)\,dD.
\]
\begin{theorem}\label{theorem:expansion}
As $p\downarrow1$, every fixed full-dimensional polytope $P$ satisfies
\begin{equation}\label{eq:scalar-expansion}
 \CP(P)=J_k(P)+\tfrac12 J_k(P)\delta|\log\delta|+\delta\LL_k(P)+o_P(\delta).
\end{equation}
If $P$ is simple, $\LL_k(P(h))$ is differentiable in the support numbers and, in total variation,
\begin{equation}\label{eq:weight-expansion}
 \lambda_p(P)=\M(P)+\tfrac12\delta|\log\delta|\,\M(P)+\delta\nabla_h\LL_k(P(h))+o_P(\delta).
\end{equation}
\end{theorem}
The relative coefficient of $\delta|\log\delta|$ is $1/2$ on polytopes
and one on balls. Section~\ref{sec:layer} separates the contributions of
flat and positively curved regions. On each facet the energy profile
at normal distance of order $\sqrt\delta$ is half-Gaussian, with width
determined by $g_F$.

Park \cite[Theorem~A]{Park} obtained a half-Gaussian layer and a relative
logarithmic coefficient of $1/2$ at strictly stable outermost minimal
boundaries in an asymptotically flat setting. Hao \cite[Proposition~6.1]{Hao}
bounds planar polygonal capacity from below in terms of side lengths
and normals. Here the profile $g_F$ has zero trace on the relative
boundary. The lower bound requires control of the flux across interfaces
between incident faces.

We prove the joint limit in Sections~\ref{sec:projection} and~\ref{sec:variation}.
Sections~\ref{sec:cones} and~\ref{sec:derivatives} identify the two limits on
polytopes, prove sharpness and determine all one-sided quotient limits.
Sections~\ref{sec:recovery} and~\ref{sec:lifting} treat recovery and general
bodies. The boundary layer estimate in Section~\ref{sec:layer}
gives~\eqref{eq:scalar-expansion}. We use it in Section~\ref{sec:rate}
to prove~\eqref{eq:tv-rate} and, by deforming the body with its normal
fan fixed,~\eqref{eq:weight-expansion}.

\section{Mean projected capacity and variation measures}\label{sec:projection}

\subsection{Normalizations}
Let $\K^m$ denote the nonempty compact convex subsets of $\R^m$ with the
Hausdorff metric. Measures are finite Borel measures with
$\|\alpha\|_{\TV}=|\alpha|(\Sn)$. We test weak convergence on continuous
functions and view spherical measures on subspaces as measures on $\Sn$
by inclusion. Write $\omega_j=\HH^j(\mathbb S^j)$, $\lin(F-F)$ for the
direction space and $\ri F$ for the relative interior, taken in the
corresponding great subsphere for spherical sections.

For $m\ge s$ let $V_m$ denote mixed volume, with repetitions in brackets. In the normalization of \cite{Schneider},
\[
 J_{m,k}(K)=\binom ms V_m(K[s],B^m[m-s]),\quad
 \Theta_{m,k}(K)=\binom{m-1}k S_k^{(m)}(K,\cdot).
\]
The second measure is the coefficient of $t^{m-1-k}$ in the surface area measure of $K+tB^m$. We omit
the ambient index $n$. Multilinearity gives
\begin{equation}\label{eq:first-variation}
 \left.\frac d{dt}\right|_{t=0^+}J_{m,k}(K+tL)=I_{\Theta_{m,k}(K)}(L),\quad
 I_{\Theta_{m,k}(K)}(K)=sJ_{m,k}(K).
\end{equation}
In dimension $s$ these are volume and ordinary surface area measure.
In dimension $d$ they are $S$ and $sS_{d-2}^{(d)}$. In particular, $S$
is twice the relative volume for sets of dimension $d-1$ and vanishes
for sets of smaller dimension.

For $m>s$, Cauchy's formula expresses the mean hyperplane projection volume of $K+tB^m$ as
$\kappa_{m-1}/(m\kappa_m)$ times its volume derivative. Comparing coefficients gives
\[
 J_{m,k}(K)=c_{m,k}\int_{\Gr(m,m-1)}J_{m-1,k}(K|E)\,dE,\qquad
 c_{m,k}=\frac{m\kappa_m}{(m-s)\kappa_{m-1}}.
\]
Since nested projections compose and $\prod_{m=d+1}^n c_{m,k}=\ck$,
iteration followed by differentiation yields
\begin{equation}\label{eq:projection}
 J_k(K)=\ck\int S(K_D)\,dD,\qquad
 \Theta_k(K)=\ck\int\Theta_{d,k}(K_D)\,dD.
\end{equation}
For the second identity differentiate along $K+tL$ and use $h_{L_D}=h_L$
on $D$. Support functions span a dense subspace of $C(\Sn)$ since adding
a large constant to a $C^2$ function makes it a support function.

\subsection{Capacity and its first variation}
In each projection space we use the capacitary Brunn--Minkowski inequality
of Colesanti and Salani \cite{CS} and the normalization of the Hadamard
formula in \cite{CNSXYZ}. For related Minkowski problems and the scalar
limit see \cite{AFM,AGHLV,Xiao}. For $Q\in\K^d$ set
\[
 \pcap_p(Q)=\inf\left\{\int_{\R^d}|\nabla f|^p\,dx:f\in C_c^\infty(\R^d),\
 f\ge1\text{ near }Q\right\}.
\]
For a body $Q$, the exterior potential $U=U_{p,Q}$, extended by one on $Q$,
minimizes the energy in the homogeneous Sobolev class. It is $p$-harmonic
off $Q$ and tends to zero at infinity. With $n_Q$ the outer normal and
$\nabla U$ the nontangential boundary gradient, put
\[
 \nu_p(Q)=\delta(n_Q)_\#\big(|\nabla U|^p\HH^{d-1}\!\restriction\partial Q\big).
\]
The Hadamard formula and capacitary Minkowski inequality \cite[Theorems~1.1 and 5.4]{CNSXYZ} give
\begin{equation}\label{eq:hadamard}
 \left.\frac d{dt}\right|_{t=0^+}\pcap_p(Q+tL)=I_{\nu_p(Q)}(L),\qquad
 I_{\nu_p(Q)}(Q)=q\pcap_p(Q),
\end{equation}
\begin{equation}\label{eq:capacitary-minkowski}
 I_{\nu_p(Q)}(L)\ge q\pcap_p(Q)^{1-1/q}\pcap_p(L)^{1/q}.
\end{equation}
For compact convex $L$, first apply both formulas to $L+\epsilon B^d$.
After translation assume $rB^d\subset Q$ and $0\in L$. Then
\[
 Q+tL\subset Q+t(L+\epsilon B^d)\subset(1+t\epsilon/r)(Q+tL).
\]
By monotonicity and homogeneity the capacity quotients differ by
$O(\epsilon)$ as $t\downarrow0$. Outer continuity extends the inequality
to $L$. Translation invariance implies $\int u\,d\nu_p(Q)=0$. At fixed
$p$ the measure is weakly continuous at bodies \cite[Lemma~4.1]{CNSXYZ}.

For $rB\subset K\subset RB$, the radial potential $(R/|x|)^{q/\delta}$ gives
\begin{equation}\label{eq:ball-bound}
 r\|\nu_p(K_D)\|_{\TV}\le q\pcap_p(K_D)\le qd\kappa_d R^q(q/\delta)^\delta.
\end{equation}
Weak continuity in local frames gives measurability in $D$. For $0\in L\subset bB$,
$K_D\subset K_D+tL_D\subset(1+tb/r)K_D$ justifies differentiation under
the integral. Thus
\begin{equation}\label{eq:direct-measure}
 \rho_p(K)=\ck\int\nu_p(K_D)\,dD,\qquad I_{\rho_p(K)}(K)=q\CP(K),
\end{equation}
and $\rho_p$ is weakly continuous at bodies for fixed $p$.

\subsection{Uniform scalar estimates}
\begin{lemma}\label{lemma:scalar}
Let $Q\subset RB^d$ be compact and convex, $0<\delta\le1/2$ and $\Delta_\delta=\delta(1+|\log\delta|)$.
For $C=C(d,R)$,
\begin{equation}\label{eq:scalar-bound}
 \delta^{-\delta/2}S(Q)-C\delta\le\pcap_p(Q)\le\delta^{-\delta}S(Q)+C\delta,\quad
 |\pcap_p(Q)-S(Q)|\le C\Delta_\delta.
\end{equation}
In particular $|\CP(K)-J_k(K)|\le C_{n,k,R}\Delta_\delta$ for $K\subset RB$.
\end{lemma}
\begin{proof}
For the upper bound choose a cutoff that decreases linearly from one to
zero between distances $\delta$ and $2\delta$ from $Q$. By Steiner's formula
this layer has volume at most $\delta S(Q)+C\delta^2$. Mollifying at a scale
below $\delta/2$ preserves admissibility.

For the lower bound translate $Q$ so that $0\in Q$, increasing $R$ if necessary.
Write $\pi_Q$ for the nearest point projection. Outside $Q$ put
$l=\dist(x,Q)$ and $Y=\nabla l=(x-\pi_Q x)/l$. Fix $T\ge\max(10R,1)$ and $a=1/8$,
and set $t=l/T$, $z=x/T$ and $z_\perp=z-(z\cdot Y)Y$. Define
\begin{equation}\label{eq:comparison-field}
 X_0(x)=\begin{cases}
 (1-at^2)Y+atz_\perp,&0<l<T,\\
 \dfrac{15}{16}\dfrac{x}{|x|}\min\{1,((T+R)/|x|)^{d-1}\},&l>T.
 \end{cases}
\end{equation}
Since $|z_\perp|\le R/T$ and $0\le z\cdot Y\le t+R/T$, we have $|X_0|\le e^{-ct^2}$ on the inner layer.
There $Y$ is locally Lipschitz, $DY\,Y=0$ and $\diver Y\ge0$ almost everywhere. Hence
\[
 \diver X_0=(1-at^2-at(z\cdot Y))\diver Y+a(d-3)t/T\ge0.
\]
The outer radial field has nonnegative divergence. At $l=T$ its normal component is at least
$(15/16)/\sqrt{1+(R/T)^2}>1-a$, so the distributional divergence across the interface is also
nonnegative.

Let $p'=p/\delta$ and truncate an admissible $f$ to $[0,1]$. We use the bounds
\[
 \int_{\R^d\setminus Q}-\nabla f\cdot X_0\,dx\ge S(Q),\qquad
 \int_{\R^d\setminus Q}|X_0|^{p'}\,dx\le C\sqrt\delta.
\]
For the first, integrate by parts on $\{l>\epsilon\}$ and use the parallel
body formula for the limiting inward flux. For the second, coarea bounds
the inner integral by $C\int_0^T e^{-cp'l^2/T^2}\,dl$ and radial integration
bounds the rest by $C(15/16)^{p'}$. H\"older's inequality yields
$\pcap_p(Q)\ge S(Q)^{1+\delta}(C\sqrt\delta)^{-\delta}$. Apply
$x^{1+\delta}\ge x-C\delta$ on bounded intervals and~\eqref{eq:projection}.
\end{proof}
\begin{lemma}\label{lemma:uniform-polytope}
For a full-dimensional polytope $Q\subset RB^d$ with at most $N$ facets,
\begin{equation}\label{eq:uniform-flat}
 |\delta^{\delta/2}\pcap_p(Q)-S(Q)|\le C_{d,R,N}\delta\qquad(0<\delta\le1/2).
\end{equation}
\end{lemma}
\begin{proof}
By~\eqref{eq:scalar-bound} only the upper bound remains. On the exterior
column of a facet $F$ with normal $v_F$ put
$b_F(y)=\dist(y,\partial_{\rm rel}F)$ and
\[
 w(y+lv_F)=\left(1-\frac l{\sqrt\delta\,b_F(y)}\right)_+,\qquad y\in\ri F,\quad l>0.
\]
Nearest points are unique, so the columns are disjoint. Set $w=1$ on
$Q$ and zero outside the columns and $Q$. Where $w$ varies, the tangential
gradient has norm at most $\sqrt\delta$ times the absolute normal derivative. Thus
\[
 \delta^{\delta/2}\int|\nabla w|^p\le(1+\delta)^{p/2}\sum_F\int_F b_F^{-\delta}\,dy.
\]
By coarea and monotonicity of the perimeter of inner parallel sets,
\[
 \int_F(b_F^{-\delta}-1)_+\,dy\le\HH^{d-2}(\partial_{\rm rel}F)
 \int_0^1(t^{-\delta}-1)\,dt\le C_{d,R}\delta.
\]
Let $\chi_\epsilon$ equal one within distance $\epsilon$ of faces of
codimension at least two and decrease linearly to zero at $2\epsilon$.
The tube has volume $O_Q(\epsilon^2)$, so the Lipschitz test
$\chi_\epsilon+(1-\chi_\epsilon)w$ increases the gradient norm by at most
$O_Q(\epsilon^{2/p-1})$. Multiply by $1+\eta$, mollify and let $\eta$,
then $\epsilon$, tend to zero at fixed $p<2$.
\end{proof}
Projection cannot increase the vertex count, so the facet counts of $P_D$
are uniformly bounded. The estimate~\eqref{eq:uniform-flat} is independent
of angles and facet volumes even where the combinatorial type changes.

\subsection{Contact and weak limits}
By the generalized Minkowski inequality and~\eqref{eq:first-variation},
membership in~\eqref{eq:admissible} is equivalent to contact and
\begin{equation}\label{eq:endpoint-support}
 I_\mu(L)\ge sJ_k(K)^{1-1/s}J_k(L)^{1/s}\qquad(L\in\K^n).
\end{equation}
For sufficiency test on $K+tL$, subtract contact and differentiate from
the right. Testing singletons gives balance, $\int u\,d\mu=0$. For
$\mu=\Theta_k(K)$ and $\dim K,\dim L\ge s\ge2$, equality characterizes
homothetic sets \cite[(3.3)]{BPSW}.

\begin{lemma}\label{lemma:weak-limits}
Suppose convex bodies $A_j\to K$, $\dim K\ge s$, $p_j\to1^+$ and positive measures $\mu_j$ satisfy
\[
 \rho_{p_j}(A_j)\preceq\mu_j,\quad I_{\mu_j}(A_j)=q_j\MC_{p_j,k}(A_j),\quad q_j=d-p_j.
\]
Every finite weak limit belongs to $\E_k(K)$. If $K$ has interior the masses are uniformly bounded.
\end{lemma}
\begin{proof}
Along a convergent subsequence, bounded masses, uniform convergence of
support functions and~\eqref{eq:scalar-bound} give contact. By balance
assume $0\in L$. Put $Q_j=(A_j)_D$, $F_j=\pcap_{p_j}$. Before averaging,
apply~\eqref{eq:capacitary-minkowski} to $Q_j$ and $Q_j+tL_D$ for $t>0$.
\[
 I_{\nu_{p_j}(Q_j)}(L_D)\ge\frac{q_j}t F_j(Q_j)^{1-1/q_j}
 \big[F_j(Q_j+tL_D)^{1/q_j}-F_j(Q_j)^{1/q_j}\big].
\]
The right side is nonnegative. After integration apply Fatou's lemma as
$j\to\infty$, using~\eqref{eq:scalar-bound}, and again as $t\downarrow0$.
Since $S(K_D)>0$ almost surely, the integrand tends to
$I_{\Theta_{d,k}(K_D)}(L_D)$, giving the comparison by~\eqref{eq:projection}.
If $K$ has interior, the $A_j$ eventually contain a common ball and the
assumed equality bounds the masses.
\end{proof}

The kernel representation below is the spherical case of Schrott and
Toneian \cite[Theorem~1.5]{ST} with the contact condition of Dare, Hug
and Kiderlen \cite[Lemma~4.2]{DHK}. For related unnormalized transport
kernels see \cite{CGK}.
\begin{lemma}\label{lemma:kernel}
Let $\alpha=\Theta_k(K)$, $\dim K\ge s$, and let $F_K(u)$ denote the exposed face. A positive measure
$\mu$ belongs to $\E_k(K)$ exactly when there is a measurable family of finite positive measures $Q_u$
with
\begin{equation}\label{eq:kernel}
 \mu=\int Q_u\,d\alpha(u),\quad
 \int v\,dQ_u(v)=u,\quad
 \supp Q_u\subset\Sn\cap\bigcap_{x\in F_K(u)}N_K(x),
\end{equation}
where the last two assertions hold $\alpha$-almost everywhere.
\end{lemma}
\begin{proof}
We prove necessity by separation. As $\pi$ ranges over
positive measures on $\Sn\times\Sn$ with second marginal $\mu$, the
vector measures $T\pi(du)=\int v\,\pi(du,dv)$ form a weakly compact convex
set. For a continuous vector field $g$, maximizing over successively finer
finite nets gives
\[
 \sup_\pi\int g\cdot dT\pi=\int h_{\conv g(\Sn)}\,d\mu
 \ge\int h_{\conv g(\Sn)}\,d\alpha\ge\int g(u)\cdot u\,d\alpha(u).
\]
By separation some $\pi$ satisfies $T\pi=u\alpha$. Disintegrate
$\pi=(a\alpha+\xi)(du)P_u(dv)$ with $\xi\perp\alpha$ and probabilities
$P_u$. Comparing the two parts of $T\pi=u\alpha$ gives
$a(u)\int v\,dP_u(v)=u$ for $\alpha$-almost every $u$, so $a(u)\ge1$.
The first moment of $P_u$ vanishes for $\xi$-almost every $u$. Hence
\[
 Q_u=a(u)P_u+\|\alpha\|_{\TV}^{-1}\int P_w\,d\xi(w)
\]
has the required marginal and first moment. Sublinearity gives
$\int h_K\,dQ_u\ge h_K(u)$ with equality almost everywhere by contact.
For each such $u$ and every $x\in F_K(u)$ the continuous nonnegative
function $h_K(v)-x\cdot v$ therefore vanishes on $\supp Q_u$. Conversely,
integrate this equality for $K$ and the sublinear inequality for each $L$.
\end{proof}

\subsection{Lifting variation measures through polar sections}\label{sub:polar-lift}
The lift replaces each direction in~\eqref{eq:direct-measure} by a measure
on extreme directions with the same first moment and support integral. The same construction
defines an endpoint measure without taking a limit.

Translate so that $aB\subset K\subset RB$, $a>0$, and take polars in
the ambient subspace. For $y\in C$ let $\Phi_C(y)$ be the smallest face of $C$ containing
$y$, so $y\in\ri\Phi_C(y)$. For $A$ with the origin in its interior
and $v$ a unit vector set $\widehat v_A=v/h_A(v)$.

Let $E$ be a linear hyperplane and $Q=A|E$. For unit $v\in E$ with $y=\widehat v_A\in\ext Q^\circ$, the
identity $Q^\circ=A^\circ\cap E$ gives $\dim\Phi_{A^\circ}(y)\le1$. Otherwise the face would contain a
segment in $E$ with midpoint $y$. Write $y=\sum_i t_i y_i$ in barycentric coordinates relative to its
one or two vertices and define
\begin{equation}\label{eq:polar-step}
 T_{A,E}\delta_v=\sum_i t_i h_A(v)|y_i|\,\delta_{y_i/|y_i|}.
\end{equation}
This measure has first moment $v$, integrates $h_A$ to $h_A(v)$ and
dominates $\delta_v$ in support order. Its directions correspond to
extreme points of $A^\circ$. For $x\in F_A(v)$ the face of $A^\circ$ exposed by $x$ is
the section of $N_A(x)$ by $x\cdot z=1$. The smallest face through $y$
is the section of the smallest cone face containing $v$. Thus the weights
in~\eqref{eq:polar-step} are the unique coefficients of $v$ in its unit
generators, independent of the interior origin.

In local frames the constraint $y\pm z\in A^\circ$ has closed graph and
compact, locally bounded sections. The maximum $m(w)$ of $w\cdot z$ is
Borel for fixed $w$, since local boundedness makes the projections of
the closed constraints $w\cdot z\ge b$ closed. This test also detects
extremality in a section. For admissible inputs the feasible set is a
singleton or a symmetric segment. In the latter case take the least $j$
with $m(e_j)>0$. The endpoint $z$ with $z_j=m(e_j)$ is Borel by
$4z_i z_j=m(e_i+e_j)^2-m(e_i-e_j)^2$. The endpoints on the line in
$A^\circ$ are $y\pm t_\pm z$, where
\[
 t_\pm=\sup\{t\in\mathbb Q_{\ge0}:y\pm tz\in A^\circ\}.
\]
Convexity gives the same supremum over real $t\ge0$, so endpoints and weights are Borel. If all
$m(e_j)$ vanish the face is a singleton. Setting the kernel to zero for inadmissible inputs gives joint
measurability.

Take a uniform flag $D_s\subset D_d\subset\cdots\subset D_n=\R^n$, $\dim D_j=j$. Let $T_{j,n}$
compose~\eqref{eq:polar-step} from $D_j$ to $D_n$ with $A=K_{D_{i+1}}$, $E=D_i$ at step $i$, and
$T_{n,n}$ the identity. Both ordinary area and capacitary measures are
concentrated on normals at regular boundary points. Each such normal
determines an exposed point of the polar, since the hyperplane defined
by the boundary point meets the polar in a singleton. We may therefore set
\begin{equation}\label{eq:polar-lifts}
 \lambda_p(K)=\ck\mathbb E T_{d,n}\nu_p(K_{D_d}),\qquad
 \M(K)=\ck c_{d,k}\mathbb E T_{s,n}\Theta_{s,k}(K_{D_s}).
\end{equation}
Here $\Theta_{s,k}$ is ordinary area measure. Preservation of support values
bounds the output mass of a unit atom by $R/a$ for any flag length.
In local frames the inputs are weakly continuous and the kernels Borel,
so successive integration of bounded Borel functions defines finite
measures in~\eqref{eq:polar-lifts}.

At each step sublinearity gives $h_L(v)\le\int h_L\,d(T_{A,E}\delta_v)$, using the
projection of $L$ to the ambient space of $A$. Equality holds for $A$ itself.
For the second average in~\eqref{eq:polar-lifts}, the unlifted measure is $\Theta_k(K)$
by iterating the projection formula down to dimension $s$. It follows that
\[
 \rho_p(K)\preceq\lambda_p(K),\qquad I_{\lambda_p(K)}(K)=q\CP(K),
 \qquad \M(K)\in\E_k(K).
\]
Both constructions commute with rotations and are invariant under translations.
Section~\ref{sec:cones} identifies these measures on polytopes.

\Needspace{9\baselineskip}
\section{Wulff variations and simultaneous limits}\label{sec:variation}

On $\F_k(K)$ all measures in $\E_k(K)$ give the same integral.
For a general continuous speed we compute the two Wulff derivatives
from the one-sided slopes of the support function.

\subsection{The weak equation and the minimizing property}
Let $\mathsf C_j(K)$ consist of the continuous speeds convex on each
$N_K(x)$ of dimension at most $n-j$. Then
$\mathsf C_j(K)\cap(-\mathsf C_j(K))=\F_j(K)$. Xi treats nonnegative
lower semicontinuous perturbations \cite[Proposition~5.3 and Theorem~5.4]{Xi}.
Here we use signed continuous speeds to test weak convergence.
By \cite[(2.4)]{Xi},
\begin{equation}\label{eq:concentration}
 S_j(K,\Sn\setminus\Omega_j(K))=0,\qquad
 \Omega_j(K)=\Sn\cap\bigcup_{\substack{x\in\partial K\\\dim N_K(x)\le n-j}}N_K(x).
\end{equation}
\begin{proposition}\label{proposition:characterization}
Let $\dim K\ge s$, $\mu$ be a finite positive measure, $\xi=\mu/\bk$ and $W(A)=V_n(A[s],B[n-s])$. The
following are equivalent.
\begin{enumerate}
\item $\mu\in\E_k(K)$.
\item $\xi$ is balanced with spanning support, $I_\xi(K)=nW(K)$ and $K$ minimizes
\begin{equation}\label{eq:functional}
 \Psi_\xi(A)=\log I_\xi(A)-s^{-1}\log W(A),\qquad \dim A\ge s.
\end{equation}
\item For every $f\in\mathsf C_k(K)$,
\begin{equation}\label{eq:one-sided-test}
 \int f\,d\mu\ge\int f\,d\Theta_k(K).
\end{equation}
\end{enumerate}
In particular these conditions imply Xi's weak Christoffel--Minkowski equation \cite[(1.11)]{Xi}
\begin{equation}\label{eq:weak-equation}
 \int f\,d\xi=\int f\,dS_k(K,\cdot)\qquad(f\in\F_k(K)).
\end{equation}
\end{proposition}
\begin{proof}
Condition (1) implies balance by~\eqref{eq:endpoint-support}. If the
support lay in $e^\perp$ for some nonzero $e$, testing $B+t[-e,e]$ would
leave the left side fixed while $J_k$ grows linearly. Conversely, balance
and spanning give $I_\xi(A)>0$ for nonsingletons by comparison with a
segment. Since $sJ_k=n\bk W$, contact is the normalization in (2).
Under it, minimality is~\eqref{eq:endpoint-support} for $\dim A\ge s$.
In lower dimensions the right side vanishes.

For the implication from (1) to (3), compare \cite[Proposition~4.3]{DHK}
for mixed area measures. Assume (1) and take $Q_u$ from Lemma~\ref{lemma:kernel}.
By~\eqref{eq:concentration}, $\Theta_k(K)$-almost every $u$ lies in a
cone $N_K(x)$ of dimension at most $n-k$ containing $\supp Q_u$.
Normalizing $Q_u$ to a probability and using convexity and homogeneity, we get
$f(u)=f(\int v\,dQ_u)\le\int f\,dQ_u$. Integration proves (3).
Conversely, testing (3) on $h_L$ and $\pm h_K$ recovers comparison and
contact. Testing both signs of tangential speeds gives~\eqref{eq:weak-equation}.
\end{proof}
For a full-dimensional minimizer in~\eqref{eq:functional}, Xi's argument \cite[Theorem~3.5]{Xi} also
gives~\eqref{eq:weak-equation} directly. For $f\in\F_k(K)$,
\[
 \Psi_\xi(K)\le\Psi_\xi(K_t^f)\le
 \log\int(h_K+tf)\,d\xi-s^{-1}\log W(K_t^f).
\]
The bounds agree at zero, where the upper bound has a minimum. Its
derivative exists by~\eqref{eq:Alexandrov-Xi} and hence vanishes.

\subsection{One-sided Wulff variations}
In the rest of this section assume $rB\subset K\subset RB$, $0<r<R$. Set
\begin{equation}\label{eq:slopes}
 g_t=\frac{h_{K_t^f}-h_K}t,\qquad a_f=\lim_{t\downarrow0}g_t,\qquad
 b_f=\lim_{t\uparrow0}g_t=-a_{-f}.
\end{equation}
The inclusion $(1-\theta)K_t^f+\theta K_{t'}^f\subset K_{(1-\theta)t+\theta t'}^f$ gives pointwise
concavity of the support function in $t$. For $c=\|f\|_\infty/r$, $(1-c|t|)K\subset
K_t^f\subset(1+c|t|)K$ near zero. Thus the slopes are bounded, $g_t$ increases to $a_f$ as
$t\downarrow0$, and
\begin{equation}\label{eq:slope-bounds}
 a_f\le f\le b_f.
\end{equation}
On each $N_K(x)$, linearity of $h_K$ makes $a_f$ and $-b_f$ sublinear.

Xi's local argument \cite[Lemma~3.2]{Xi} shows that $a_f=b_f=f$ on
any cone $N_K(x)$ where $f(v)=w\cdot v$. Indeed, on its spherical section
$(w-\epsilon x)\cdot v\le f(v)-\epsilon r$. The strict inequality with
$f$ persists in a neighbourhood of the section. On the compact complement
$h_K(v)-x\cdot v$ has a positive minimum. Thus $x+t(w-\epsilon x)\in K_t^f$
for small $t>0$. Let $\epsilon\downarrow0$ and repeat with $-f$.

The second line of~\eqref{eq:one-sided} is the case of ball reference
bodies in \cite[(9.2)]{DHK}, with our normalization of $J_k$.
We give the argument for both functionals.
\begin{lemma}\label{lemma:Wulff}
For every $f\in C(\Sn)$ the one-sided derivatives exist and satisfy
\begin{equation}\label{eq:one-sided}
 \begin{aligned}
 D_f^+\CP(K)&=\int a_f\,d\rho_p(K),& D_f^-\CP(K)&=\int b_f\,d\rho_p(K),\\
 D_f^+J_k(K)&=\int a_f\,d\Theta_k(K),& D_f^-J_k(K)&=\int b_f\,d\Theta_k(K).
 \end{aligned}
\end{equation}
\end{lemma}
\begin{proof}
Fix $D$ and set $Q_t=(K_t^f)_D$, $H(t)=\pcap_p(Q_t)^{1/q}$ and $\nu_t=\nu_p(Q_t)$. Projection restricts
the support function, so $(h_{Q_t}-h_{Q_0})/t=g_t|_D$. Applying~\eqref{eq:capacitary-minkowski} in both
orders gives for $t>0$
\[
 \frac{\int g_t\,d\nu_t}{qH(t)^{q-1}}\le
 \frac{H(t)-H(0)}t\le\frac{\int g_t\,d\nu_0}{qH(0)^{q-1}}.
\]
Fix a small $b>0$. For $0<t<b$, $g_t\ge g_b$, so the first numerator
is at least $\int g_b\,d\nu_t$, which tends to $\int g_b\,d\nu_0$ by
weak continuity. Letting $b\downarrow0$ and using bounded convergence
gives the same limit as the upper bound. Returning to the $q$th power
gives the right derivative $\int a_f\,d\nu_0$. The dilation bounds before
\eqref{eq:slope-bounds} and~\eqref{eq:ball-bound} dominate the capacity
quotients uniformly in $D$, allowing integration.

For $J_k$ take $H(t)=J_k(K_t^f)^{1/s}$ and apply~\eqref{eq:endpoint-support}
in both orders with $\Theta_k(K)$ and $\Theta_k(K_t^f)$. Weak continuity
of area measures gives the same argument with exponent $s$. Replacing
$f$ by $-f$ gives both left derivatives.
\end{proof}
\begin{proof}[Proof of Theorem~\ref{theorem:tangential}\,(1)]
By definition $\nu_p(K_D)\ll S_{d-1}^{(d)}(K_D,\cdot)$. The mean of these area measures is proportional
to $S_{d-1}(K,\cdot)$ by iterating the projection identity for degree $d$ down to dimension $d$ and
differentiating. Thus
\begin{equation}\label{eq:ac}
 \rho_p(K)\ll S_{k+1}(K,\cdot).
\end{equation}
For $f\in\F_{k+1}(K)$, the local argument and~\eqref{eq:concentration}
give $a_f=b_f=f$ almost everywhere for $\rho_p(K)$. The first equality
in~\eqref{eq:fixed-p} follows from Lemma~\ref{lemma:Wulff}.

The proof of Lemma~\ref{lemma:kernel} uses only $\alpha\ne0$, positivity,
$\alpha\preceq\mu$ and $I_\alpha(K)=I_\mu(K)$. By~\eqref{eq:polar-lifts}
we can take $\alpha=\rho_p(K)$ and $\mu=\lambda_p(K)$. In the proof of
Proposition~\ref{proposition:characterization}, the cone now has
dimension at most $n-k-1$ by~\eqref{eq:ac}. Linearity on this cone yields
$\int f\,dQ_u=f(u)$ almost everywhere, proving the second equality.
\end{proof}

\subsection{Uniform control of secants}
\begin{lemma}\label{lemma:secants}
Set $B_{p,K,f}(t)=(\CP(K_t^f)-\CP(K))/t$. For $\|f\|_\infty\le M$, $1<p\le3/2$, $0<t\le a\le a_0$ and
$B(t)=B_{p,K,f}(t)$,
\begin{equation}\label{eq:secants}
 B(a)-Ca\le B(t)\le B(-a)+Ca,\qquad B(t)\le D_f^+\CP(K)+Ct.
\end{equation}
The constants $a_0>0$ and $C$ depend only on $r,R,M,n,k$.
\end{lemma}
\begin{proof}
Choose $a_0$ so that $(r/2)B\subset K_t^f\subset2RB$ for $|t|\le2a_0$. The Wulff inclusion,
monotonicity and the capacitary Brunn--Minkowski inequality \cite{CS} make $H$ of
Lemma~\ref{lemma:Wulff} concave on this interval. The ball formula bounds $H$ above and away from zero,
hence $H$ is uniformly Lipschitz on $[-a_0,a_0]$. Uniformly in $D$,
\[
 \frac{H(u)^q-H(0)^q}u=qH(0)^{q-1}\frac{H(u)-H(0)}u+O(|u|).
\]
For $0<t\le a$, concavity gives
\[
 \frac{H(a)-H(0)}a\le\frac{H(t)-H(0)}t
 \le H'_+(0)\le\frac{H(0)-H(-a)}a .
\]
Multiply by $qH(0)^{q-1}$, substitute the expansion at $a,t,-a$ and
integrate. The comparison with $H'_+(0)$ and Lemma~\ref{lemma:Wulff}
give the last bound in~\eqref{eq:secants}.
\end{proof}
\begin{proof}[Proof of Theorem~\ref{theorem:tangential}\,(2)]
After a common translation the $K_i$ eventually satisfy the same ball
bounds. Fix a small $a>0$. The functions $h_{K_i}\pm af_i$ converge
uniformly and have a common positive lower bound. Comparison with dilates
then gives $[h_{K_i}\pm af_i]\to K_{\pm a}^f$. By Lemma~\ref{lemma:scalar},
\[
 B_{p_i,K_i,f_i}(\pm a)\to\frac{J_k(K_{\pm a}^f)-J_k(K)}{\pm a}.
\]
Write $B_i=B_{p_i,K_i,f_i}$. If $t_i<0$, apply~\eqref{eq:secants} to
$-f_i$ at $-t_i$ and use $B_{p,K,f}(t)=-B_{p,K,-f}(-t)$. For either
sign, once $i$ is large enough,
\[
 B_i(a)-Ca\le B_i(t_i)\le B_i(-a)+Ca .
\]
Take the lower and upper limits in $i$ with $a$ fixed, then let
$a\downarrow0$. By~\eqref{eq:Alexandrov-Xi} both bounds tend to
$\int f\,d\Theta_k(K)$. This order of limits proves~\eqref{eq:joint}
without dividing the error in~\eqref{eq:scalar-bound} by $|t_i|$.

For $K_i=K$ and $f_i=f$, part~(1) gives the derivative at each $p_i$
since $\F_k(K)\subseteq\F_{k+1}(K)$. Choose $0<t_i<1/i$ so that the
quotient differs from the derivative by less than $1/i$. The convergence
of the derivatives follows from~\eqref{eq:joint}.
\end{proof}

\subsection{A criterion for a unique variation}
For finite positive $\alpha$ put $H_K(\alpha)=\{\mu\ge0:\alpha\preceq\mu,\ I_\mu(K)=I_\alpha(K)\}$.
Thus $H_K(\Theta_k(K))=\E_k(K)$. For $J=J_k$ or $\CP$ let $\alpha$ be its first variation at $K$.
For $J_k$, the representation below is \cite[(9.3)]{DHK} after normalization.
The same Hahn--Banach argument applies to mean projected capacity.

\begin{proposition}\label{proposition:minmax}
For every $f\in C(\Sn)$,
\begin{equation}\label{eq:extrema}
 D_f^+J(K)=\min_{\mu\in H_K(\alpha)}\int f\,d\mu,\qquad
 D_f^-J(K)=\max_{\mu\in H_K(\alpha)}\int f\,d\mu.
\end{equation}
\end{proposition}
\begin{proof}
For $t>0$, comparison at $K_t^f$ and contact at $K$ give
$\int g_t\,d\alpha\le\int g_t\,d\mu\le\int f\,d\mu$. Put $L(g)=\int a_g\,d\alpha$.
The inclusion $\tfrac12(K_{2t}^g+K_{2t}^{g'})\subset K_t^{g+g'}$ makes $L$
superadditive. It is monotone, positively homogeneous and bounded by
$(R/r)\|\alpha\|_{\TV}\|g\|_\infty$ in absolute value. Since $L(f)+L(-f)\le0$,
Hahn--Banach extends the functional on the line through $f$ to a linear
$\ell\ge L$ with $\ell(f)=L(f)$. Positivity and continuity give a representing
measure $\mu$. The paths $K+tA$ yield $\ell(h_A)\ge I_\alpha(A)$ for
all $A\in\K^n$, and $\pm h_K$ give contact. This proves the minimum formula
by~\eqref{eq:one-sided}. Change signs for the maximum.
\end{proof}
For $f\in\mathsf C_k(K)$, Proposition~\ref{proposition:characterization} and~\eqref{eq:extrema} give
the signed continuous version of \cite[Proposition~5.3]{Xi}, $D_f^+J_k(K)=\int f\,d\Theta_k(K)$. For
$f\in\mathsf C_{k+1}(K)$ the kernel argument with~\eqref{eq:ac} yields
\[
 D_f^+\CP(K)=\int f\,d\rho_p(K)\le\int f\,d\lambda_p(K).
\]

\begin{corollary}\label{corollary:unique-speed}
For a convex body $K$ and $f\in C(\Sn)$ the following are equivalent.
\begin{enumerate}
\item The limit in~\eqref{eq:joint} holds for all indicated sequences.
\item $D_fJ_k(K)$ exists.
\item $\int f\,d\mu$ is independent of $\mu\in\E_k(K)$.
\end{enumerate}
These conditions hold on $\F_k(K)$ and characterize it for polytopes.
\end{corollary}
\begin{proof}
By Proposition~\ref{proposition:minmax}, (2) and (3) are equivalent.
The common integral is $\int f\,d\Theta_k(K)$ since $\Theta_k(K)\in\E_k(K)$.
Under (2) the endpoint slopes in the secant argument agree, proving (1).

Conversely, fix $K,f$ and let $t_i\to0$ with either prescribed sign.
Choose $p_i\to1^+$ so that $\Delta_{p_i-1}=o(|t_i|)$. Lemma~\ref{lemma:scalar}
bounds the difference between the capacity and $J_k$ quotients by
$2C\Delta_{p_i-1}/|t_i|$. Thus (1) forces the two one-sided derivatives
of $J_k$ to agree. The polytope assertion follows from
Theorem~\ref{theorem:tangential}\,(3), proved in Section~\ref{sec:derivatives}.
\end{proof}
By Lemma~\ref{lemma:weak-limits} and Theorem~\ref{theorem:recovery}, (3) means precisely that every
polyhedral approximation gives the same limiting pairing with the lifts.

\begin{example}\label{example:singularities}
We use the body in \cite[Example~9.6]{DHK} to illustrate joint convergence
for speeds outside $\F_k(K)$. In coordinates
$x=(a,y,b)\in\R\times\R^{n-2}\times\R$, set
\[
 K=\{x:|x|^2+\sqrt{a^2+|y|^4}\le1\}.
\]
The norm of $(|a|,|y|^2)$ is convex by coordinatewise monotonicity in the positive quadrant. The
quadratic term gives strict convexity. The only singular boundary points are $x_\pm=\pm e_n$, where the
directional derivative of the square root is $|v_1|$. Thus
\[
 N_K(x_\pm)=\{t(\lambda e_1\pm2e_n):t\ge0,\ |\lambda|\le1\}.
\]
The constant speed one lies outside $\F_k(K)$ for $k\le n-2$. Yet
the arcs $\Gamma_\pm=N_K(x_\pm)\cap\Sn$ are null for every area measure.
By strict convexity the points of $\partial(K+\tau B)$ with these normals
form exactly $x_\pm+\tau\Gamma_\pm$. The arcs have zero $(n-1)$-measure,
so comparing coefficients gives $S_j(K,\Gamma_\pm)=0$ for every $j$.
All other supporting points are regular. Thus both derivatives exist
by~\eqref{eq:one-sided} and~\eqref{eq:ac}, and
Corollary~\ref{corollary:unique-speed} gives joint convergence for every
continuous speed.
\end{example}

By Corollary~\ref{corollary:unique-speed} and~\eqref{eq:one-sided}, joint
convergence is equivalent to $a_f=b_f$ almost everywhere for $S_k(K,\cdot)$.
By \cite[Lemma~9.2]{DHK}, equality at $u$ means that $f$ is linear on
the unique face of $N_K(x)$ containing $u$ in its relative interior,
where $x\in\ri F_K(u)$.
For polytopes this forces linearity on every cone in~\eqref{eq:spaces}
by Theorem~\ref{theorem:tangential}. Example~\ref{example:singularities}
shows how this implication can fail. Under what geometric conditions
is tangency necessary in~\eqref{eq:Alexandrov-Xi}?

\section{Limiting measures on polytopes}\label{sec:cones}

\subsection{Conical coordinates}
Assume $rB\subset P=P(h)\subset RB$, $r>0$, with one inequality per facet. Write $|F|=\HH^{\dim F}(F)$,
$N_P(F)$ for the normal cone at a relative interior point and $\Gamma_F=N_P(F)\cap\Sn$. On $\ri
F\times\Gamma_F$ the map $(x,u)\mapsto x+tu$ has area factor $t^{n-1-\dim F}$. Stratifying
$\partial(P+tB)$ by nearest points and comparing coefficients gives
\begin{equation}\label{eq:face-area}
 \Theta_k(P)=\sum_{F\in\Faces_k(P)}|F|\,\HH^{n-1-k}\!\restriction\Gamma_F.
\end{equation}
\begin{example}\label{example:weak-only}
Fix a $k$-face $F$, put $\alpha=\Theta_k(P)\!\restriction\ri\Gamma_F$, $w=\int u\,d\alpha(u)$ and
\[
 \mu=\Theta_k(P)-\tfrac12\alpha+\tfrac12|w|\delta_{w/|w|}.
\]
For $x\in F$, $x\cdot w=\int h_P\,d\alpha>0$. Linearity on $N_P(F)$
gives $\int f\,d\mu=\int f\,d\Theta_k(P)$ for every $f\in\F_k(P)$,
hence balance and contact. Since $\mu\ge\Theta_k(P)/2$, its support spans
by Proposition~\ref{proposition:characterization}. Thus $P$
solves~\eqref{eq:weak-equation} for $\xi=\mu/\bk$.
But $\dim N_P(F)\ge2$, so~\eqref{eq:face-area} and the strict triangle
inequality give $|w|<\alpha(\Sn)$. Hence $I_\mu(B)<I_{\Theta_k(P)}(B)$,
violating~\eqref{eq:one-sided-test} and ruling out $\mu$ as a limit
in Lemma~\ref{lemma:weak-limits}.
For a related construction on the three-dimensional cube see
\cite[Example~4.6]{DHK}.
\end{example}
For $v\in\Sn$ define
\[
 U_P(v)=\{a\in[0,\infty)^N:\textstyle\sum_i a_i u_i=v,\ a\cdot h=h_P(v)\},
 \quad g_z(v)=\min_{a\in U_P(v)}z\cdot a,\quad G_z=-g_{-z}.
\]
Extend both slopes homogeneously. Pairing the moment equation with a
point of $\ri F_P(v)$ shows that only facets containing $F_P(v)$ can
occur. On these indices the moment equation alone implies contact.
Thus $U_P(v)$ is nonempty and $\sum_i a_i\le R/r$. For positive $\tau$ set
\[
 A_P(\tau)=\left\{\int a(v)\,d\tau(v):a\text{ measurable},\ a(v)\in U_P(v)\ \tau\text{-a.e.}\right\}.
\]
The selections form a bounded weak-star closed convex subset of
$L^\infty(\tau;\R^N)$. Since integration is weak-star continuous,
$A_P(\tau)$ is compact and convex. To choose optimizers measurably,
order the independent subsets of normals and take the first optimal basic solution.

\begin{lemma}\label{lemma:affine-fan}
For $P_t=P(h+tz)$, $h_{P_t}$ is affine on each of $[-a,0]$ and $[0,a]$ for some $a=a(P,z)>0$, with
slopes $G_z$ and $g_z$, respectively. Moreover
\begin{equation}\label{eq:support-extrema}
 W(P)=A_P(\Theta_k(P)),\quad D_z^+J_k(P)=\min_{b\in W(P)}z\cdot b,\quad
 D_z^-J_k(P)=\max_{b\in W(P)}z\cdot b.
\end{equation}
\end{lemma}
\begin{proof}
By linear programming duality,
$h_{P_t}(v)=\min\{(h+tz)\cdot a:a\ge0,\ \sum_i a_i u_i=v\}$.
The slopes at zero are the extrema over the optimizers there.
For each independent $n$-tuple the candidate vertex and its slacks
are affine in $t$. There are finitely many such tuples, so the slacks
have fixed signs on each sufficiently short open interval to either
side of zero. The fan is constant on each interval, uniformly in $v$.
The inclusions $(1-|t|\|z\|_\infty/r)P\subset P_t\subset(1+|t|\|z\|_\infty/r)P$
ensure continuity at zero. The slopes are therefore continuous in $v$.
For $0\le t\le a$ we have $P_t=(1-t/a)P+(t/a)P_a$. Multilinearity gives
$D_z^+J_k(P)=\int g_z\,d\Theta_k(P)$, with $G_z$ on the left.

Sublinearity and contact give $A_P(\Theta_k(P))\subset W(P)$.
Conversely, test $b\in W(P)$ on $P_t$ for $t>0$, subtract contact and
divide by $t$. Then $z\cdot b\ge\int g_z\,d\Theta_k(P)$. Measurable
selection identifies the right side as the minimum over $A_P(\Theta_k(P))$.
Separation proves equality of the sets, and changing signs gives the maximum.
\end{proof}

\subsection{The half-angle formula in the base dimension}
For a $d$-polytope $Q$ each $k$-face $H$ is a ridge with adjacent normals $v_-,v_+$ at angle
$\alpha_H\in(0,\pi)$. Its normal arc has the parametrization
\[
 u(t)=\frac{\sin(\alpha_H-t)}{\sin\alpha_H}v_-+\frac{\sin t}{\sin\alpha_H}v_+,\qquad 0\le t\le\alpha_H.
\]
Each coefficient integrates to $\tan(\alpha_H/2)$. By~\eqref{eq:face-area}
and~\eqref{eq:support-extrema} the unique facet measure in $\E_k(Q)$ in dimension $d$ is
\begin{equation}\label{eq:half-angle}
 M_Q=\sum_{H\in\Faces_k(Q)}|H|\tan(\alpha_H/2)(\delta_{v_-}+\delta_{v_+}).
\end{equation}
Every weak limit of $\nu_p(Q)$ belongs to this class by Lemma~\ref{lemma:weak-limits}.
Since the masses are bounded and the support is fixed and finite,
$\|\nu_p(Q)-M_Q\|_{\TV}\to0$, as in \cite[Theorem~4.1]{ZZZ}.

\subsection{The two limits at a fixed polytope}
Choose $\Flag=(D_d,\ldots,D_n)$ by taking successive uniform hyperplanes
from $\R^n$ down to $D=D_d$. For an $m$-polytope $A$ and almost every
hyperplane $E$, each face $F$ projects to dimension $\min(\dim F,m-1)$.
In a direction in $E$, projection takes the exposed face of $A$ onto
that of $A|E$. Thus each facet of $A|E$ comes from a ridge of $A$, and
its normal lies in the relative interior of the ridge arc. Split the unit
atom at this normal using the sine coefficients above. Composing these
maps from $D_d$ to $\R^n$ defines the positive linear map $T^P_\Flag$.

Each step preserves the first moment and support integral. Thus $T^P_\Flag\delta_v\in U_P(v)$ in weight
coordinates and the whole lift has norm at most $R/r$. In local frames projected vertices come from a
fixed list, determinant tests determine incidence, and coefficients are continuous on pieces of fixed
ranks and incidences. This proves measurability.

At a projected facet normal the polar face is the segment joining the
two normalized incident normals. Hence~\eqref{eq:polar-step} gives the
same sine coefficients. Lifting ordinary area measure from dimension
$s$ to $d$ and averaging with factor $c_{d,k}$ gives a facet measure
in $\E_k(Q)$, necessarily $M_Q$. Conditioning~\eqref{eq:polar-lifts}
on $D_d$ yields
\begin{equation}\label{eq:flag-measures}
 \begin{aligned}
 \lambda_p(P)&=\ck\mathbb E_{\Flag} T^P_\Flag\nu_p(P_D),\\
 \rho_*(P)&=\ck\int_{\Gr(n,d)}M_{P_D}\,dD,\qquad
 \M(P)=\ck\mathbb E_{\Flag} T^P_\Flag M_{P_D}.
 \end{aligned}
\end{equation}
These measures are translation invariant and orthogonally equivariant. For $n=d$ the map is the identity.

\begin{proposition}\label{proposition:polytope-limits}
The measures in~\eqref{eq:flag-measures} are well defined, with $\rho_p(P)\to\rho_*(P)$ and
$\lambda_p(P)\to\M(P)$ in total variation. Moreover
\[
 \begin{aligned}
 \rho_p(P)&\preceq\lambda_p(P),& I_{\rho_p(P)}(P)&=I_{\lambda_p(P)}(P)=q\CP(P),\\
 \Theta_k(P)&\preceq\rho_*(P)\preceq\M(P),& I_{\rho_*(P)}(P)&=I_{\M(P)}(P)=sJ_k(P).
 \end{aligned}
\]
For $n>d$ the last three measures are pairwise mutually singular with strictly increasing masses.
\end{proposition}
\begin{proof}
The fixed-dimensional limit, \eqref{eq:ball-bound} and $\|T^P_\Flag\|\le R/r$
allow dominated convergence in the mean total variation norms.
The comparisons and equalities follow from sublinearity, preservation
of support values and~\eqref{eq:projection}. Before multiplication by
$|H|$, the mass of each arc increases from $\alpha_H$ to
$2\tan(\alpha_H/2)>\alpha_H$ in~\eqref{eq:half-angle}. The strict triangle
inequality increases the mass at every nontrivial lifting step.

Almost surely each facet normal of $P_D$ lies in $\ri\Gamma_G$ for some
$G$ of dimension $d-1$. Each facet has positive capacitary mass.
Indeed, if its mass vanished, moving its plane outward would leave the
pairing with $\nu_p(P_D)$ unchanged. Capacity increases strictly by
uniqueness of the minimizing potential and $U<1$ outside the original
body, contradicting~\eqref{eq:capacitary-minkowski}. The half-angle
masses are positive as well.

For each $G$, $D\cap\lin(G-G)^\perp$ is a uniform unoriented line in $\lin(G-G)^\perp$. A direction in
$\ri\Gamma_G$ exposes $G|D$ as a facet almost surely by the rank condition. Thus both direct measures
have the null sets of $S_{k+1}(P,\cdot)$ by~\eqref{eq:face-area} at that order. For $n>d$ the three
measures are carried by disjoint relative interiors of normal cones at $k$-faces, $(k+1)$-faces and
facets, respectively.
\end{proof}

\subsection{Sections of a normal cone}
A random two-dimensional section of a $k$-face cone determines the
initial masses for the lift. This description gives the density of
the direct limit on $(k+1)$-face cones and the strict comparisons in Section~\ref{sec:derivatives}.
Put $c=n-k$, $W_H=\lin(H-H)^\perp$ for each face $H$, and $C=N_P(F)$ for $F\in\Faces_k(P)$. Take a uniform flag $\mathbf
L=(L_2\subset\cdots\subset L_c=W_F)$, $\dim L_j=j$. When $\Gamma_F\cap L_2$ is an arc of positive
length $\alpha$ with endpoints $v_\pm$, start with $A_2(C,\mathbf
L)=\tan(\alpha/2)(\delta_{v_-}+\delta_{v_+})$. At step $j<c$ an extreme unit generator $v$ of $C\cap
L_j$ lies almost surely inside a two-dimensional face of $C\cap L_{j+1}$. For its unit boundary
generators $w_\pm$, write $v=a_-w_-+a_+w_+$ and replace $\delta_v$ by
$a_-\delta_{w_-}+a_+\delta_{w_+}$. Denote the final measure by $A(C,\mathbf L)$. Set $\alpha$ and both
measures to zero for empty or degenerate sections.

\begin{figure}[htbp]
\centering
\begin{tikzpicture}[scale=1.28,font=\small]
\foreach \i/\txt in {0/Normal arc,1/Endpoint masses,2/Facet weights}{
 \begin{scope}[shift={({3.8*\i},0)}]
 \draw[gray] (1,0)--(0,1)--(-1,0)--(0,-1)--cycle;
 \coordinate (A) at (-.6,.4); \coordinate (B) at (.75,-.25);
 \ifnum\i=0
 \draw[very thick] (A)--(B);
 \node[left=2pt] at (-1,0) {$u_2$}; \node[right=2pt] at (1,0) {$u_1$};
 \node[above] at (0,1) {$u_3$}; \node[below] at (0,-1) {$u_4$};
 \else
 \draw[gray,dashed] (A)--(B);
 \fi
 \ifnum\i=1
 \fill (A) circle (1.6pt) (B) circle (1.6pt);
 \node[above left] at (A) {$v_-$}; \node[below right] at (B) {$v_+$};
 \fi
 \ifnum\i=2
 \draw[very thick] (-1,0)--(0,1) (1,0)--(0,-1);
 \foreach \p in {(1,0),(-1,0),(0,1),(0,-1)} \fill \p circle (1.6pt);
 \fi
 \node at (0,-1.72) {\txt};
 \end{scope}}
\end{tikzpicture}
\caption{A flag in a three-dimensional cone, shown in the plane $x_3=1$.
The arc projects to a chord. The two endpoint masses split along the
indicated edges. Dots mark atom locations only.}
\label{fig:flag}
\end{figure}
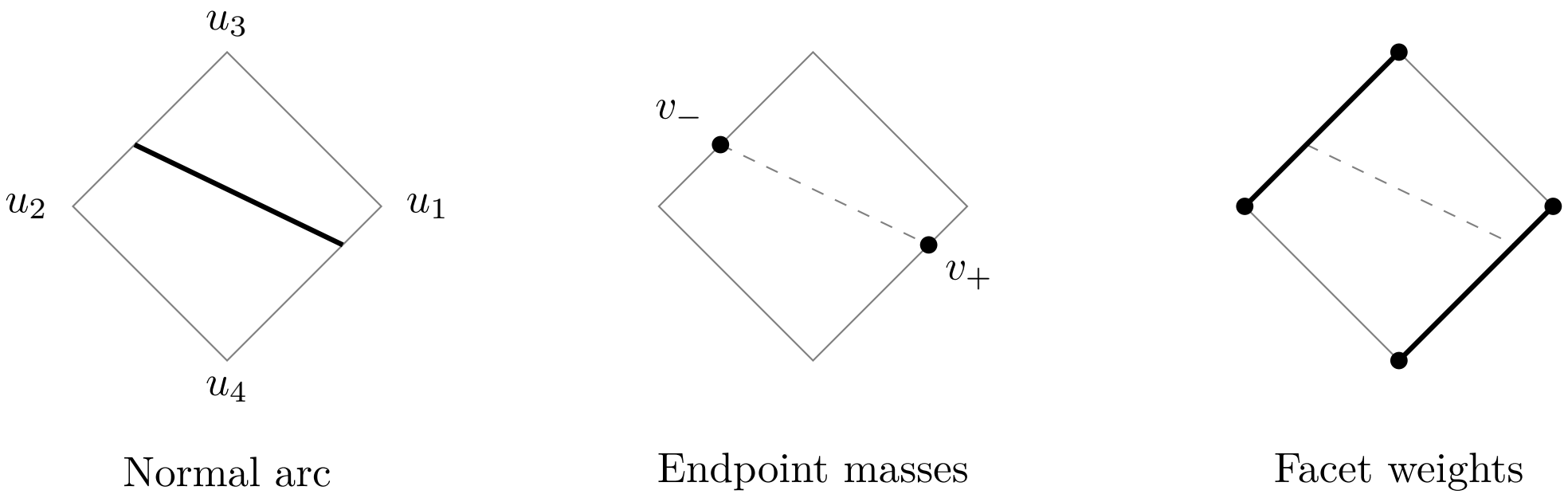

\begin{theorem}\label{theorem:cone-flags}
With $C_F=N_P(F)$,
\begin{equation}\label{eq:sections}
 \begin{aligned}
 \rho_*(P)&=\frac{\omega_{c-1}}{2\pi}\sum_{F\in\Faces_k(P)}|F|\,\mathbb E_{\mathbf L}A_2(C_F,\mathbf L),\\
 \M(P)&=\frac{\omega_{c-1}}{2\pi}\sum_{F\in\Faces_k(P)}|F|\,\mathbb E_{\mathbf L}A(C_F,\mathbf L).
 \end{aligned}
\end{equation}
Replacing $A_2$ in the first line by arc length on $\Gamma_F\cap L_2$ gives $\Theta_k(P)$.
\end{theorem}
\begin{proof}
For almost every flag $\Flag$, each face $H$ projects to dimension
$\min(\dim H,m)$ in $D_m$ and $\dim(W_H\cap D_m)=\max(m-\dim H,0)$.
Only finitely many rank conditions are involved. A direction in the
relative interior of a ridge cone of $P_D$ exposes a face of $P$ that
projects onto the ridge. This face must be a $k$-face $F$. Restricting
the supporting inequalities to $D$ gives the cone $C_F\cap D$.
Since the direction lies in $\ri C_F$, we have
$\ri(C_F\cap D)=D\cap\ri C_F$, so $F$ is unique. Conversely, each
$W_F\cap D$ meeting $\ri C_F$ gives such a ridge. The rank conditions
exclude sections of positive length confined to a boundary great sphere.

The same direction exposes $F|D_{k+j}$ with cone $C_F\cap L_j$, $L_j=W_F\cap D_{k+j}$. Conditionally on
$D_{k+j+1}$, the next hyperplane is transverse to the spans of all nonzero faces of $C_F\cap L_{j+1}$.
Thus the face containing an extreme ray of $C_F\cap L_j$ in its relative interior has dimension two. By
face duality this is exactly the ridge cone in the lift.

The projected ridge has volume $|F|b_F(D)$, where $b_F(D)$ is the
$k$-Jacobian of $\operatorname{pr}_D$ on $W_F^\perp$. Rotations of $W_F$
fixing $W_F^\perp$ pointwise preserve $b_F(D)$ and act transitively on
the flags $\mathbf L$. The weighted flag measure is therefore Haar
probability times $\mathbb E b_F(D)$, independent of $F$. Mean arc length
on a random great circle equals $2\pi/\omega_{c-1}$ times spherical area,
also after restriction to $\Gamma_F$. Comparing~\eqref{eq:projection}
with~\eqref{eq:face-area} now gives $\ck\mathbb E b_F(D)=\omega_{c-1}/(2\pi)$.
Formula~\eqref{eq:half-angle} gives the first identity.
Lifting the resulting atoms gives the second.
\end{proof}
In Figure~\ref{fig:flag} the unit rays are $(\pm e_1+e_3)/\sqrt2$ and $(\pm e_2+e_3)/\sqrt2$, numbered
as in Section~\ref{sec:pyramids}. The directions $v_-=(-3,2,5)/\sqrt{38}$ and $v_+=(3,-1,4)/\sqrt{26}$
satisfy
\[
 v_-=(3u_2+2u_3)/\sqrt{19},\qquad v_+=(3u_1+u_4)/\sqrt{13}.
\]
The coefficients refer to unit generators. The figure shows the intersections
of their rays with $x_3=1$.

\begin{corollary}\label{corollary:mass-gap}
The excess mass is
\[
 \rho_*(P)(\Sn)-\Theta_k(P)(\Sn)=
 \frac{\omega_{c-1}}{2\pi}\sum_{F\in\Faces_k(P)}|F|\,\mathbb E_{\mathbf L}[2\tan(\alpha/2)-\alpha]>0.
\]
\end{corollary}
\begin{proof}
Subtract the arc formulas. In each cone the event $\alpha>0$ has positive
probability. Integrating $\tan^2(t/2)\ge t^2/4$ yields
$2\tan(t/2)-t\ge t^3/12$ for $0\le t<\pi$.
\end{proof}

\subsection{Density and boundary behaviour of the direct limit}
Suppose $c\ge3$. For $G\in\Faces_{k+1}(P)$ and $F\in\Faces_k(G)$ let $b_{FG}\in W_F\cap W_G^\perp$ be
the inward unit conormal of $\Gamma_G$ in $\Gamma_F$.

\Needspace{9\baselineskip}
\begin{theorem}\label{theorem:density}
On $\ri\Gamma_G$ the density of $\rho_*(P)$ with respect to $\HH^{c-2}$ is
\begin{equation}\label{eq:density}
 f_G(v)=\frac2{\omega_{c-2}}\sum_{F\in\Faces_k(G)}|F|\int_{\Gamma_F}
 \frac{b_{FG}\cdot y}{(1+v\cdot y)[1-(v\cdot y)^2]^{(c-1)/2}}\,d\HH^{c-1}(y).
\end{equation}
It extends continuously to $\Gamma_G$, bounded above and away from zero. For spherical distance
$0<a\le1$ between $v,w$ in the patch,
\begin{equation}\label{eq:modulus}
 |f_G(v)-f_G(w)|\le C_P a\log(2/a).
\end{equation}
\end{theorem}
\begin{proof}
Fix $F$ and put $b=b_{FG}$. For a uniform two-plane $L\subset W_F$ choose either unit direction $v$ of
$L\cap b^\perp$ with equal probability and put $\eta=\operatorname{pr}_L b/|\operatorname{pr}_L b|$.
Then $v$ is uniform on $W_G\cap\Sn$. Given $v$, the conditional law on the unit hemisphere of $W_F\cap
v^\perp$ with $b\cdot\eta>0$ is
\[
 (b\cdot\eta)\,d\HH^{c-2}(\eta)/\kappa_{c-2}.
\]
Indeed, the Gaussian representation of a uniform direction gives
$(b\cdot\eta)^2=|\operatorname{pr}_L b|^2$ the law
$\operatorname{Beta}(1,(c-2)/2)$. At fixed $b\cdot\eta$, invariance under
maps fixing $b$ makes $v$ uniform. Given $v$, the direction of
$\eta-(b\cdot\eta)b$ is uniform in $W_F\cap v^\perp\cap b^\perp$, with
both signs equally likely when $c=3$. Projection onto the unit ball
gives the normalized law above.

For $v\in\ri\Gamma_G$ let $\ell(v,\eta)$ be the exit angle of the arc entering $\Gamma_F$ along $\eta$.
Counting both signs and using $\omega_{c-1}=2\pi\kappa_{c-2}$, \eqref{eq:sections} gives the
contribution
\[
 \frac{2|F|}{\omega_{c-2}}\int_{b\cdot\eta>0}(b\cdot\eta)\tan(\ell(v,\eta)/2)\,d\HH^{c-2}(\eta).
\]
Use $\tan(\ell/2)=\int_0^\ell(1+\cos t)^{-1}dt$ and $y=v\cos t+\eta\sin t$. Then $b\cdot
y=(b\cdot\eta)\sin t$ and the area factor is $\sin^{c-2}t$. Only incident $F\subset G$ contribute by
face duality, giving~\eqref{eq:density}.

Each $\Gamma_F$ is compact in an open hemisphere, so $t$ stays away
from $\pi$. Since $0\le b\cdot y\le\sin t$, the kernel and its equatorial
derivative are bounded by $C_Pt^{2-c}$ and $C_Pt^{1-c}$, respectively.
The two caps of radius $2a$ about $v,w$ contribute $O_P(a)$. On the
complement, integration along the short arc gives $O_P(a\log(2/a))$.
This proves~\eqref{eq:modulus} and the upper bound. For the lower bound,
the denominator is at most two and the numerator is positive on $\ri\Gamma_F$.
\end{proof}

To compute the logarithmic term in~\eqref{eq:modulus}, take $G\subset T$
of dimensions $k+1,k+2$. At $v_0\in\ri\Gamma_T$ let $a$ be the inward
unit conormal of $\Gamma_T$ in $\Gamma_G$ and put $v_t=v_0\cos t+a\sin t$.
For $F\in\Faces_k(G)$ denote the interior dihedral angle of $\Gamma_F$
along $\Gamma_T$ by $\beta_{F,T}$.

\begin{proposition}\label{proposition:boundary-log}
As $\epsilon\downarrow0$,
\[
 f_G(v_\epsilon)-f_G(v_0)=\frac{\epsilon\log(1/\epsilon)}{2\pi}
 \sum_{F\in\Faces_k(G)}|F|\sin^2\beta_{F,T}+O_{P,v_0}(\epsilon).
\]
\end{proposition}
\begin{proof}
Write $b=b_{FG}$, $y=v_0\cos r+\xi\sin r$ for unit $\xi\in W_F\cap v_0^\perp$, $A=\xi\cdot a$,
$B'=\xi\cdot b$. Exactly two facets meet along $\Gamma_T$, so for $0<r<r_0$ small the angular domain
$D$ is given almost everywhere by $\arg(A+iB')\in[0,\beta_{F,T}]$. Set $R_t=\arccos(v_t\cdot y)$. Since
$R'_0=-A$ and $b\cdot y=B'\sin r$, the kernel in~\eqref{eq:density} satisfies
\[
 K_t=\frac{b\cdot y}{(1+\cos R_t)\sin^{c-1}R_t},\qquad
 K'_0\sin^{c-2}r=AB'\frac{(c-1)\cot r-\tan(r/2)}{1+\cos r}.
\]
For $r<2\epsilon$ both integrals are $O(\epsilon)$ by the kernel bound. For $r\ge r_0$ their difference
is $O(\epsilon)$. On $2\epsilon\le r\le r_0$, $0\le t\le\epsilon$, we have $r/2\le R_t\le3r/2$,
$|R'_t|\le1$ and $R''_t=\cot R_t(1-(R'_t)^2)$. Thus $|K''_t|\le Cr^{-c}$ and the integrated remainder
is at most $C\epsilon^2\int_{2\epsilon}^{r_0}r^{-2}dr=O(\epsilon)$. Hence
\[
 \int_{\Gamma_F}(K_\epsilon-K_0)\,d\HH^{c-1}=
 \frac{c-1}2\epsilon\log(1/\epsilon)\int_D AB'\,d\HH^{c-2}(\xi)+O(\epsilon).
\]
The polar angle of $(A,B')$ is uniform independently of the radius, with $\mathbb E(A^2+(B')^2)=2/(c-1)$. Therefore
\[
 \int_D AB'\,d\HH^{c-2}=\frac{\omega_{c-2}}{2\pi}\frac2{c-1}
 \int_0^{\beta_{F,T}}\cos\phi\sin\phi\,d\phi
 =\frac{\omega_{c-2}\sin^2\beta_{F,T}}{2\pi(c-1)}.
\]
Multiplying by $2|F|/\omega_{c-2}$ and summing gives the stated coefficient.
\end{proof}
For a four-dimensional cube of side length $\ell$ and $k=1$ the four edges of each square have angles
$\pi/2$, giving the coefficient $2\ell/\pi$.

\section{One-sided derivatives and strict selection}\label{sec:derivatives}

A Wulff speed specifies more than the velocities of the facet planes.
To prove the sharpness assertion in Theorem~\ref{theorem:tangential},
we first determine which facet velocities admit a tangential extension.

\subsection{Linear relations among facet normals}
For a face $F$ put
\[
 V(F)=\{b\in\R^N:b_i=0\ (i\notin I(F)),\ \textstyle\sum_i b_i u_i=0\},
 \qquad V_j=\sum_{F\in\Faces_j(P)}V(F).
\]
Then $V_{k+1}\subset V_k$, and compatibility at all $j$-faces is equivalent
to $z\in V_j^\perp$. On $N_P(F)$ we may add representations on $I(F)$,
since pairing with any point of $F$ gives contact. Thus $g_z$ is sublinear
there. For $v\in\ri\Gamma_F$, subtract a small multiple of the sum of all
generating rays and decompose the remainder. This gives a representation
positive on $I(F)$, which we can perturb in both directions along any
vector in $V(F)$. Evaluating linear functions on the extreme rays now gives
\begin{equation}\label{eq:compatibility}
 g_z(v)=G_z(v)\iff z\perp V(F)\iff g_z\text{ is linear on }N_P(F).
\end{equation}
\begin{proposition}\label{proposition:traces}
For $T_Pf=(f(u_i))_{i=1}^N$ and $0\le j\le n-1$ we have
\begin{equation}\label{eq:trace}
 T_P\F_j(P)=V_j^\perp.
\end{equation}
The restriction to $\F_0(P)$ is injective.
\end{proposition}
\begin{proof}
Linearity on $j$-face cones implies the relations in $V_j$. Conversely for $z\in V_j^\perp$,
Lemma~\ref{lemma:affine-fan} gives continuity of $g_z$, with $g_z(u_i)=z_i$.
By~\eqref{eq:compatibility} it is linear on these cones. Every face of dimension at least $j$ contains
a $j$-face, so $g_z\in\F_j(P)$. Vertex cones cover the sphere, proving injectivity for $j=0$.
\end{proof}
By Lemma~\ref{lemma:affine-fan}, $P(h+tz)=[h_P+tg_z]$ for $0\le t\le a$
and $[h_P+tG_z]$ for $-a\le t\le0$. Both defining functions are support
functions. Other extensions of the same facet values can give different paths.

\subsection{Derivatives with respect to support numbers}
Set $A_p=A_P(\rho_p(P))$ and $A_*=A_P(\rho_*(P))$. Integrating the base
measure against flag probability times $\ck$ gives a measure on $(\Flag,v)$
whose second marginal is the direct average. Conditional averaging at
fixed $v$ preserves the convex constraint $U_P(v)$. Hence $\lambda_p(P)\in A_p$
and $\M(P)\in A_*$. Lemma~\ref{lemma:affine-fan}, \eqref{eq:hadamard}
and homogeneity yield
\begin{equation}\label{eq:support-derivatives}
 \begin{aligned}
 D_z^+\CP(P)&=\int g_z\,d\rho_p(P)=\min_{b\in A_p}z\cdot b,\\
 D_z^-\CP(P)&=\int G_z\,d\rho_p(P)=\max_{b\in A_p}z\cdot b.
 \end{aligned}
\end{equation}
Indeed, project $(1-t/a)P+(t/a)P_a$ and differentiate the resulting
dilate of a Minkowski sum. The inclusions in Lemma~\ref{lemma:affine-fan}
bound the quotients uniformly in $D$. Reversing $z$ gives the left derivative.

By Proposition~\ref{proposition:polytope-limits} the same formulas hold
in the limit with $\rho_*,A_*$ in place of $\rho_p,A_p$. The null sets
identified there, together with~\eqref{eq:face-area} and~\eqref{eq:compatibility},
give the criteria in Theorem~\ref{theorem:support-motion}.
As a function of $h$, $\CP$ is differentiable precisely when every
$(k+1)$-face cone is simplicial. For $J_k$ the corresponding condition
concerns the $k$-face cones. Indeed, inball comparison at nearby support
vectors gives a local Lipschitz bound, so the difference quotients are
equicontinuous in unit directions. Agreement of all directional derivatives
with one linear functional thus implies Fr\'echet differentiability.
At fixed $p$ the gradient is $\lambda_p(P)$.

\subsection{The two strict comparisons}
\begin{lemma}\label{lemma:positive-splitting}
For almost every $D$ and every facet normal $v$ of $P_D$, the conditional mean of $T^P_\Flag\delta_v$
given $D$ is positive on every facet containing $G=F_P(v)$.
\end{lemma}
\begin{proof}
When $d=n$, $G$ is a facet and the lift fixes $\delta_v$. Otherwise $W=\lin(G-G)^\perp$ satisfies
$W\cap D=\R v$, $\dim W=n-d+1$. Projection induces an isomorphism $W/\R v\to D^\perp$. Given $D$, the
next space adds a uniform line in $D^\perp$, so $W\cap D_{d+1}$ has full support among planes through
$v$ in $W$. The section of $N_P(G)$ contains $v$ in its relative interior.

For $i\in I(G)$ take a plane near $\operatorname{span}(v,u_i)$. One endpoint of its arc is close to
$u_i$, by continuity of radial exit from an interior point of a compact transverse slice. Its splitting
coefficient is positive. Extremality places $u_i$ outside the closed cone of the remaining rays, so
every admissible representation of that endpoint on $I(G)$ uses $i$. Contact and nonnegativity keep all
subsequent contributions on $I(G)$. This event has positive conditional probability.
\end{proof}
\begin{proposition}\label{proposition:strictness}
For $\psi\in\mathsf C_k(P)$,
\[
 \int\psi\,d\Theta_k(P)\le\int\psi\,d\rho_*(P)\le\int\psi\,d\M(P).
\]
The first equality holds precisely on $\F_k(P)$ and the second precisely on $\F_{k+1}(P)$.
\end{proposition}
\begin{proof}
By Theorem~\ref{theorem:cone-flags} the first gap is a positive weighted sum of expectations of
\[
 \int_0^\alpha[a(t)\psi(v_-)+b(t)\psi(v_+)-\psi(u(t))]\,dt
\]
with the sine coefficients preceding~\eqref{eq:half-angle}.
Sublinearity makes the integrand nonnegative. Its integral vanishes
precisely when the restriction to the section is linear, by continuity.
If $\psi$ is nonlinear on a cone, continuity and homogeneity give independent
relative interior vectors $y,w$ with $\psi(y+w)<\psi(y)+\psi(w)$.
Every plane near their span contains a nearby pair satisfying the same
strict inequality. Such planes have positive probability, even when
$\dim W_F=2$ and there is only one plane.

For the second comparison, condition on $D$ and a facet normal
$v\in\ri\Gamma_G$ of $P_D$. By Lemma~\ref{lemma:positive-splitting},
$v=\sum_{i\in I(G)}c_i u_i$ with every $c_i>0$. Since $N_P(G)$ lies in
a $k$-face cone, $\psi(v)\le\sum_i c_i\psi(u_i)$. In case of equality,
take a supporting linear functional $L$ for $\psi$ on the cone at $v$.
It exists by subdifferentiability in the relative interior and homogeneity. Then
\[
 0=\sum_{i\in I(G)}c_i\big(\psi(u_i)-L(u_i)\big).
\]
Each summand is nonnegative. Thus $\psi=L$ at all the generators, and
sublinearity gives $\psi\le L$ throughout the cone. The reverse inequality
holds by construction. Each patch has positive $\rho_*$-mass by
Proposition~\ref{proposition:polytope-limits}, so equality of the integrals
forces linearity on every such cone. Linearity conversely gives equality.
\end{proof}
\begin{proof}[Proof of Theorem~\ref{theorem:tangential}\,(3)]
We first prove continuity of $a_f$ and $-b_f$. Monotonicity
in~\eqref{eq:slopes} gives lower semicontinuity of $a_f$. For $v_i\to v$
in a closed cone of the fan, write $v_i=(1-\epsilon_i)v+w_i$.
Among the defining inequalities $L\ge0$ with $L(v)>0$, take $\epsilon_i$
to be the maximum of zero and the numbers $1-L(v_i)/L(v)$.
The remaining inequalities hold automatically. Then $0\le\epsilon_i\to0$
and $w_i\to0$ within the cone. Sublinearity and boundedness on the sphere
give $\limsup a_f(v_i)\le a_f(v)$. This suffices since the fan is finite.
Applying the argument to $-f$ proves continuity of $-b_f$.

By~\eqref{eq:one-sided} the difference of the left and right derivatives
is the integral of $b_f-a_f\ge0$ against $\rho_p(P)$ or $\Theta_k(P)$.
By continuity, Proposition~\ref{proposition:polytope-limits}
and~\eqref{eq:face-area}, it vanishes precisely when the slopes agree
on every $(k+1)$-face cone or every $k$-face cone, respectively.
Then~\eqref{eq:slope-bounds} makes $f$ both sublinear and superlinear
there. Part~(1) and~\eqref{eq:Alexandrov-Xi} give the converses.

The right and left derivatives tend to $\int a_f\,d\rho_*(P)$ and
$\int b_f\,d\rho_*(P)$ by total variation convergence. Applying
Proposition~\ref{proposition:strictness} to $a_f,-b_f$ shows that the
right derivative commutes with the limit exactly when $a_f\in\F_k(P)$,
and the left derivative exactly when $b_f\in\F_k(P)$. Both slopes equal
$f$ at facet normals by the local argument after~\eqref{eq:slope-bounds}.
If both derivatives commute, the slopes agree on the extreme rays and
hence, by linearity, throughout each $k$-face cone. There $f$ equals
their common value. Part~(2) proves the converse.
\end{proof}
\begin{example}\label{example:constant-cube}
Take $P=[-1,1]^n$ and constant speed $f=1$ as in Xi's counterexample \cite[(1.3)]{Xi}. Moving the
original facets with velocity $T_Pf$ gives $(1+t)P$ for either sign. The Wulff shape is $P+tB$ for
$t\ge0$ and $(1+t)P$ for $-1<t<0$. In the latter case use the axial constraints and $(1+t)h_P\le h_P+t$
on $\Sn$. Thus $a_f=1$, $b_f=h_P$ and
\[
 D_f^+J_k(P)=\Theta_k(P,\Sn)<\rho_*(P,\Sn)=\lim_{p\downarrow1}D_f^+\CP(P).
\]
The left derivatives commute by contact, with limiting value $sJ_k(P)$. The facet trace also comes from
$h_P\in\F_0(P)$, explaining the two-sided derivative along the facet motion.
\end{example}
\begin{proof}[Proof of Theorem~\ref{theorem:support-motion}]
Apply Proposition~\ref{proposition:strictness} to $g_z$ and $-G_z=g_{-z}$ in $\mathsf C_k(P)$. Their
pairings with $\M(P)$ are $\pm z\cdot\M(P)$. By~\eqref{eq:compatibility} the equality criteria are
$z\perp V_k$ and $z\perp V_{k+1}$ respectively. Equations~\eqref{eq:support-extrema}
and~\eqref{eq:support-derivatives} give~\eqref{eq:strict-gaps}.

If $z$ is nonconstant on $W(P)$, then $z\notin V_k^\perp$, so $z\cdot b$
lies strictly between the two supporting values of $W(P)$ for every
$b\in A_*$. In all other directions the supporting values agree. Separation
in the ambient space and then in the affine hull of $W(P)$ yields
$A_*\subset\ri W(P)$, in particular $\M(P)\in\ri W(P)$.

In fact $\lambda_p(P)\in\ri A_p$ and $\M(P)\in\ri A_*$. Fix
$z\notin V_{k+1}^\perp$ and a $(k+1)$-face $G$ where compatibility fails.
By Lemma~\ref{lemma:positive-splitting}, almost surely all incident
coefficients of the conditional mean representation of $v\in\ri\Gamma_G$
are positive. Choose a vector in $V(G)$ with nonzero pairing against $z$.
Small perturbations along this vector in either direction show that the
mean pairing lies strictly between the extrema. Both direct measures
give the patch positive mass, so integration preserves strictness for
each functional nonconstant on the corresponding weight set.
\end{proof}

\subsection{All limits of difference quotients}
\begin{theorem}\label{theorem:quotient-limits}
Fix $P$, any $p_j\to1^+$ and $f\in C(\Sn)$. As $t_j\to0$ through positive and negative numbers,
respectively, the sets of limits of $B_{p_j,P,f}(t_j)$ are
\begin{equation}\label{eq:intervals}
 \left[D_f^+J_k(P),\int a_f\,d\rho_*(P)\right],\qquad
 \left[\int b_f\,d\rho_*(P),D_f^-J_k(P)\right].
\end{equation}
Both reduce to points exactly for $f\in\F_k(P)$. For $B_p(t)=(\CP(P(h+tz))-\CP(P))/t$ the corresponding intervals are
\[
 [D_z^+J_k(P),\textstyle\int g_z\,d\rho_*(P)],\quad
 [\textstyle\int G_z\,d\rho_*(P),D_z^-J_k(P)].
\]
Both reduce to points exactly for $z\in V_k^\perp$.
\end{theorem}
\begin{proof}
For $0<t_j<a$ take the lower bound and the last upper bound
in~\eqref{eq:secants}. Let $j\to\infty$ and then $a\downarrow0$.
Lemmas~\ref{lemma:scalar} and~\ref{lemma:Wulff} and
Proposition~\ref{proposition:polytope-limits} confine every limit
to the first interval. Its lower endpoint is attained at $a_j=\sqrt{p_j-1}$ since
$\Delta_{p_j-1}/a_j\to0$. For the upper endpoint choose $0<r_j<a_j$
with quotient within $1/j$ of the right derivative. Continuity on
$[r_j,a_j]$ gives every intermediate limit. Replacing $f$ by $-f$
handles negative steps. The singleton criterion follows from Theorem~\ref{theorem:tangential}\,(3).

For facet motions apply Lemma~\ref{lemma:affine-fan} with $g_z$ on the
right and $G_z$ on the left, followed by Theorem~\ref{theorem:support-motion}.
\end{proof}
\Needspace{10\baselineskip}
\begin{example}\label{example:four-cube}
Keep $k=1$ as in the three-dimensional example, but take $Q=[-1,1]^4$
and average over three-dimensional subspaces. Put
$m(u)=\min_{1\le i\le3}|u_i|$ and $f(u)=h_Q(u)+\sgn(u_1)m(u)$.
On a normal cone of a square at most two coordinates are nonzero, so $f=h_Q$.
On the cone generated by $e_1,e_2,e_3$ the added term vanishes on
the three rays and is positive in the relative interior. Thus
$f\in\F_2(Q)\setminus\F_1(Q)$.

The 24 squares have area four and exterior angle $\pi/2$, so
$J_1(Q)=24\cdot4\cdot\pi/4=24\pi$. We can also compute this coefficient
by projection. Write $D=v^\perp$ with $v$ uniform on $\mathbb S^3$.
Almost surely any three projected coordinate vectors are independent.
Each pair $i<j$ therefore generates two opposite parallelogram facets
of $Q_D$, one for each choice of normal in $D$ perpendicular to the
pair. By the Gram determinant each has area $4\sqrt{1-v_i^2-v_j^2}$.
Representing $v$ by a normalized Gaussian vector shows that
$v_i^2+v_j^2$ has the $\operatorname{Beta}(1,1)$ law, uniform on $[0,1]$.
Consequently
\[
 \mathbb E S(Q_D)=8\binom42\int_0^1\sqrt{1-x}\,dx=32,\qquad
 C_{4,1}\mathbb E S(Q_D)=\tfrac{3\pi}{4}\cdot32=24\pi .
\]
By~\eqref{eq:ac}, $\rho_p(Q)$ is concentrated on the normal arcs of
the two-dimensional faces. Hence~\eqref{eq:fixed-p}, \eqref{eq:direct-measure} and
Lemma~\ref{lemma:scalar} give
\[
 D_f\MC_{p,1}(Q)=\int h_Q\,d\rho_p(Q)=(3-p)\MC_{p,1}(Q)\longrightarrow 48\pi.
\]
To compute the endpoint slopes, put $a=1+t$, $b=|t|<a$, $\sigma=\sgn(t)$ and
$r_\sigma(u)=\min\{(-\sigma u_1)_+,|u_2|,|u_3|\}$ for $0<|t|<1/2$. The axial constraints give
$Q_t^f\subset aQ$, so
\[
 h_{Q_t^f}\le\min\{a h_Q,h_Q+tf\}=a h_Q-b r_\sigma .
\]
To attain this bound, take three copies of $aQ$ and impose one extra
constraint on each, respectively $-\sigma x_1\le a-b$, $|x_2|\le a-b$
and $|x_3|\le a-b$. The maximum of the three support functions is
$a h_Q-b r_\sigma$. Their convex hull therefore lies in $Q_t^f$ and
attains the bound.

The two support slopes are $a_f=h_Q-r_{+1}$ and $b_f=h_Q+r_{-1}$. On the normal cone of an edge
parallel to $e_i$, $i\le3$, we have $u_i=0$. Only the eight edges parallel to $e_4$ contribute to the
correction to $2J_1(Q)$. Each has length two. Their normal cones partition the sphere $\mathbb S^2$ in
$e_4^\perp$ up to boundaries. Since $r_\sigma$ equals $m$ on one hemisphere and vanishes on the other,
\eqref{eq:one-sided} and~\eqref{eq:face-area} give
\[
 D_f^+J_1(Q)=48\pi-\ell,\qquad D_f^-J_1(Q)=48\pi+\ell,\qquad
 \ell=\int_{\mathbb S^2}m\,d\HH^2>0.
\]
In the sector $0\le u_3\le u_2\le u_1$, height $z=u_3$ and azimuth $\theta$ satisfy
$0\le\theta\le\pi/4$, $0\le z\le\sin\theta/\sqrt{1+\sin^2\theta}$. Since $d\HH^2=dz\,d\theta$,
integrating $m=z$ on this sector and using all 48 signed permutations gives
\[
 \ell=24\int_0^{\pi/4}\frac{\sin^2\theta}{1+\sin^2\theta}\,d\theta
 =24\left(\frac{\pi}{4}-\frac{\arctan\sqrt 2}{\sqrt 2}\right).
\]
Since $a_f=b_f=h_Q$ on the normal arcs carrying $\rho_*(Q)$, contact and~\eqref{eq:intervals} show that
for any prescribed $p_j\to1^+$ the sets of possible quotient limits are
\[
 [48\pi-\ell,48\pi]\quad(t_j\to0^+),\qquad [48\pi,48\pi+\ell]\quad(t_j\to0^-).
\]
By symmetry and contact $\M(Q)$ has mass $6\pi$ at each of the eight facet normals.
\end{example}
\Needspace{12\baselineskip}

For support-number perturbations the following estimate gives the rate
of approach to the outer endpoint. With $B_p(t)$ as in
Theorem~\ref{theorem:quotient-limits} and $0<\delta\le1/2$,
\[
 |B_p(t)-D_z^+J_k(P)|\le C_{P,z}(t+\delta|\log\delta|+\delta/t),\quad 0<t\le a_0.
\]
Indeed, along the positive Minkowski interpolation, $J_k(P(h+tz))$ is
polynomial in $t$. The projected facet counts are uniformly bounded, so
averaging~\eqref{eq:uniform-flat} at $P(h+tz)$ and $P$ gives
\[
 \delta^{\delta/2} B_p(t)
 =\frac{J_k(P(h+tz))-J_k(P)}{t}+O_{P,z}(\delta/t).
\]
The quotient on the right is $D_z^+J_k(P)+O_{P,z}(t)$, and
$\delta^{-\delta/2}=1+O(\delta|\log\delta|)$. Thus every choice of
positive steps with $t\to0$ and $\delta/t\to0$ selects $D_z^+J_k(P)$.
For the weights themselves the order of the two limits can matter.

\Needspace{7\baselineskip}
\begin{corollary}\label{corollary:iterated}
If $V_k\ne\{0\}$, some support perturbations give distinct iterated limits of $\lambda_p(P_t)$.
\end{corollary}
\begin{proof}
Choose generic $z\notin V_k^\perp$ so that $P_t$ is simple with constant
fan for small $t>0$. Extra active constraints at candidate vertices
exclude only finitely many proper hyperplanes. The unique conical
coordinates $a_z(v)$ on the refined fan are continuous, piecewise linear
and independent of $t$. At zero, $a_z(v)\in U_P(v)$ and
$a_z(v)\cdot z=g_z(v)$. Any other minimizer would remain optimal for
positive $t$, contradicting uniqueness. By weak continuity at fixed $p$,
Proposition~\ref{proposition:polytope-limits} and continuity of area measures,
\[
 \lim_{p\downarrow1}\lim_{t\downarrow0}\lambda_p(P_t)=\int a_z\,d\rho_*(P),\qquad
 \lim_{t\downarrow0}\lim_{p\downarrow1}\lambda_p(P_t)=\int a_z\,d\Theta_k(P).
\]
The first vector lies in $\ri W(P)$ and the second uniquely minimizes $z$ on $W(P)$. Their pairings
with $z$ differ by~\eqref{eq:strict-gaps}.
\end{proof}

\section{Recovery and prescription of facet weights}\label{sec:recovery}

The freedom to perturb the facet normals in Theorem~\ref{theorem:recovery}
matters in higher codimension. With the normals fixed, only finitely many
points of $A_*$ are attainable, and the attainable set can be disconnected.

\subsection{The endpoint inverse problem}
Xi \cite[Theorems~B and~3.5]{Xi} proves weak solvability for balanced
data with spanning support. For recovery we need uniqueness and continuity
of the normalized minimizer in Proposition~\ref{proposition:characterization}.
Fix translations by setting the Steiner point to zero and put
\[
 \beta_\mu=\min_{e\in\Sn}\int_{\Sn}|e\cdot u|\,d\mu(u).
\]
Then $\beta_\mu>0$ exactly when the support spans $\R^n$.

\begin{proposition}\label{proposition:inverse}
A finite positive measure $\mu$ belongs to $\E_k(K)$ for some $K$ with
$\dim K\ge s$ if and only if it is balanced and $\beta_\mu>0$.
The solution $K_\mu$ is unique up to translation. After normalization
to Steiner point zero, weak convergence of the data within this class
implies Hausdorff convergence of the solutions.
\end{proposition}
\begin{proof}
Necessity follows from Proposition~\ref{proposition:characterization}. For sufficiency maximize
$J_k(A)$ under $I_\mu(A)=1$ and Steiner point zero. Then $0\in A$ and for every $x\in A$,
\[
 1\ge\int(x\cdot u)_+\,d\mu(u)=\tfrac12\int|x\cdot u|\,d\mu(u)\ge\tfrac12\beta_\mu|x|.
\]
Compactness gives a maximizer with $J_k(A)>0$ by comparison with a normalized ball. The segment
argument gives $I_\mu(L)>0$ for nonsingletons. Thus $J_k(L)^{1/s}\le J_k(A)^{1/s}I_\mu(L)$ for all $L$.
Taking $K=tA$ with $t^{s-1}=1/(sJ_k(A))$ yields contact and~\eqref{eq:endpoint-support}.

For two solutions $K,L$, cross-testing~\eqref{eq:endpoint-support} gives $J_k(K)=J_k(L)$. Hence
\[
 sJ_k(L)=I_\mu(L)\ge I_{\Theta_k(K)}(L)\ge sJ_k(K)^{1-1/s}J_k(L)^{1/s}
\]
holds with equality, forcing translation equivalence and uniqueness of the normalized maximizer.

Suppose $\mu_i\wto\mu$. Equicontinuity gives uniform convergence in $e$
in the definition of $\beta_{\mu_i}$. Thus the maximizers stay bounded,
and comparison with balls bounds their objective values away from zero.
Any subsequential limit is feasible. For $I_\mu(L)=1$, comparison with
$L/I_{\mu_i}(L)$ and passage to the limit prove optimality. Uniqueness
then gives convergence of the maximizers and hence of the scaling factors.
\end{proof}

\subsection{General position and simultaneous approximation}
\begin{lemma}\label{lemma:general-position}
Let $\mu=\sum_{i=1}^N m_i\delta_{u_i}$ be balanced with spanning support, distinct $u_i$, positive
$m_i$ and every $n$ normals independent. Then $K_\mu$ is a full-dimensional polytope with precisely
these facet normals. Every positive-dimensional proper face has a simplicial normal cone. Moreover
$W(K_\mu)=\{\mu\}$ and $\M(K_\mu)=\mu$.
\end{lemma}
\begin{proof}
Balance and spanning imply that the $u_i$ positively span $\R^n$.
Enclose the maximizer $A$ of Proposition~\ref{proposition:inverse} by
the halfspaces $x\cdot u_i\le h_A(u_i)$. Their intersection has the same
cost and no smaller $J_k$, so uniqueness up to translation and inclusion
force equality. If $A$ had codimension $l>0$, the active normals at a
relative interior point would positively span the $l$-dimensional
orthogonal complement. This requires at least $l+1$ normals there,
contrary to independence since $l+1\le n-s+1\le n$.

Put $P=K_\mu$. At a relative interior point of a positive-dimensional proper face $F$ the active
normals have rank $r=n-\dim F<n$. There are exactly $r$ active normals since any $r+1$ of them would be
dependent and $r+1\le n$. These generate the extreme rays of $N_P(F)$.

By~\eqref{eq:face-area} and~\eqref{eq:kernel} the measure is carried by the finite union of closed
spherical $k$-face cones. Each atom is active on some $k$-face and, since $k\ge1$, generates an extreme
ray there and defines a facet. Thus $U_P(v)$ is a singleton for $\Theta_k(P)$-almost every $v$.
Apply~\eqref{eq:support-extrema} and Proposition~\ref{proposition:polytope-limits}.
\end{proof}
\begin{proof}[Proof of Theorem~\ref{theorem:recovery}]
Assertion (3) implies (2), which implies (1) by
Lemma~\ref{lemma:weak-limits}. Suppose $\mu\in\E_k(K)$. Partition the sphere
into finitely many Borel cells of mesh $\epsilon_i\downarrow0$.
Replace each cell $E$ of positive mass by $|v_E|\delta_{v_E/|v_E|}$,
where $v_E=\int_E u\,d\mu(u)$. This preserves balance. Since
$|v_E|\ge(1-\epsilon_i^2/2)\mu(E)$, the approximations converge weakly
and eventually span $\R^n$. Perturb the directions by less than $1/i$
so that every $n$ are independent. Restore balance by solving for the
weights of an independent $n$-tuple. By continuity we can make the
perturbations small enough to keep all weights positive and their
total absolute change below $1/i$.

Let $\mu_i$ be the resulting measures and align the Steiner points of
$K_i=K_{\mu_i}$ and $K$. Proposition~\ref{proposition:inverse} and
Lemma~\ref{lemma:general-position} give $K_i\to K$ and $\M(K_i)=\mu_i$.
By Proposition~\ref{proposition:polytope-limits} choose strictly increasing
$N_i$ so that $\|\lambda_{p_j}(K_i)-\mu_i\|_{\TV}<1/i$ whenever $j\ge N_i$.
Take $P_j=K_i$ for $N_i\le j<N_{i+1}$ and $P_j=K_1$ before the first block.

For $b\in W(P)$, fix a facet ray and an incident $k$-face cone. The
other rays generate a closed cone that omits the chosen ray. On an open
patch every representation must therefore use it. By~\eqref{eq:face-area}
and~\eqref{eq:support-extrema}, $b_i>0$ for every $i$. Perturbing and
rebalancing these atoms directly preserves the facet count.
\end{proof}

For the four-dimensional cube in Example~\ref{example:four-cube}, the
mutually singular measures $\Theta_1(Q)$, $\rho_*(Q)$ and $\M(Q)$ all
integrate $f$ to $48\pi$. Indeed, $f-h_Q$ is odd and $\Theta_1(Q)$ is
even, while $f=h_Q$ on the arcs and facet normals carrying the other two
measures. Joint convergence in~\eqref{eq:joint} requires agreement on
all of $\E_1(Q)$ by Corollary~\ref{corollary:unique-speed}. In this
example~\eqref{eq:extrema} and convexity give
\[
 \left\{\int f\,d\mu:\mu\in\E_1(Q)\right\}=[48\pi-\ell,48\pi+\ell].
\]
Theorem~\ref{theorem:recovery} realizes every value in this interval as a
limit of pairings with lifts along the prescribed exponents. Direct averages
cannot recover $\M(Q)$, since their weak limits at $Q$ are nonatomic by
Theorem~\ref{theorem:bounds}.

\begin{corollary}\label{corollary:weak-weights}
Let $X(P)$ consist of $b\in[0,\infty)^N$ satisfying~\eqref{eq:weak-equation} at $P$ with
$\xi=\bk^{-1}\sum_i b_i\delta_{u_i}$. Then
\[
 X(P)=(\M(P)+V_k)\cap[0,\infty)^N=\operatorname{aff} W(P)\cap[0,\infty)^N.
\]
It strictly contains $W(P)$ whenever $V_k\ne\{0\}$.
\end{corollary}
\begin{proof}
Subtract the weak equation for $\M(P)$ from that for $b$. Equation~\eqref{eq:trace} gives $b-\M(P)\in
V_k$. By~\eqref{eq:support-extrema} and~\eqref{eq:compatibility} a functional is constant on $W(P)$
precisely for coefficients in $V_k^\perp$, giving the affine hull. Choose a nonzero direction in $V_k$
with a negative component. Starting from $\M(P)>0$ move until a coordinate first vanishes. The endpoint
lies in $X(P)$ and violates the positivity just proved. Compactness excludes even nearby strictly
positive points of this segment from $W(P)$.
\end{proof}

\subsection{Exact prescription at a fixed exponent}
\begin{theorem}\label{theorem:prescription}
Let $\mu=\sum_{i=1}^N m_i\delta_{u_i}$ be balanced with $\beta_\mu>0$, distinct $u_i$, positive $m_i$
and every $n-k$ normals independent. For each $1<p<2$ there exists a full-dimensional
polytope $P_p$ with exactly these facet normals and $\lambda_p(P_p)=\mu$.
The maximizers constructed below, after rescaling and aligning Steiner points,
converge to $K_\mu$ as $p\downarrow1$.
\end{theorem}
\begin{proof}
Maximize $\CP(P(h))$ on the compact simplex $h_i\ge0$, $\sum_i m_i h_i=1$.
Since $0\in P(h)$ and $I_\mu(P(h))\le1$, the radius is at most $2/\beta_\mu$.
For $h^{(j)}\to h$, every limit of points in $P(h^{(j)})$ satisfies the
inequalities of $P(h)$. Smooth tests admissible for a fixed projection
of $P(h)$ are therefore eventually admissible for the corresponding
projections of $P(h^{(j)})$. Reverse Fatou and the ball bound give upper
semicontinuity. Equal support numbers give a positive competitor.

A tube cutoff around a set of dimension at most $k$ has energy
$O(\epsilon^{d-k-p})$ in dimension $d$, so its capacity vanishes.
A maximizer $A$ thus has dimension at least $s$. Since $l+1\le n-k$ for
any possible positive codimension $l$, the relative interior argument
of Lemma~\ref{lemma:general-position} shows that $A$ has interior.
Choose $x_0$ in its interior and replace each $h_i$ by $h_i-x_0\cdot u_i$.
This translation preserves the constraint by balance and makes every
$h_i$ strictly positive.

Some inequalities might still be redundant. To differentiate
$F(h)=\CP(P(h))$ we retain them all and consider
\[
 U_h(v)=\{a\ge0:\ \textstyle\sum_i a_i u_i=v,\quad a\cdot h=h_A(v)\}.
\]
For unit $v$ every such $a$ satisfies $\sum_i a_i\le h_A(v)/\min_i h_i$.
Pairing with a relative interior point of the exposed face $F_A(v)$ shows
that only constraints active there can have a positive coefficient.
By Proposition~\ref{proposition:polytope-limits}, for $\rho_p(A)$-almost
every $v$ this face has dimension $s$. Its active normals have rank
$n-s=n-k-1$. Since any $n-k$ of the given normals are independent, there
are precisely $n-s$ active normals and they are independent.

Each active inequality defines a facet. For an active index $i$,
independence lets us solve $w\cdot u_i=0$ and $w\cdot u_j=-1$ for all
other active indices. A short step along $w$ from the relative interior
point leaves only the $i$th constraint active. Thus an open patch of its
hyperplane lies in $A$. It follows that $U_h(v)=\{a(v)\}$ almost
everywhere for $\rho_p(A)$, with $a_i(v)=0$ there for each redundant
index $i$. The finite choice of active sets makes $a$ measurable.

The slack argument of Lemma~\ref{lemma:affine-fan} applies to the full
list of inequalities. At each candidate vertex all slacks, including
those of constraints redundant at zero, have fixed signs on either side
of zero for small $|t|$. Thus the support functions along $h+tz$ are
affine on each side with slopes $\min_{a\in U_h(v)}z\cdot a$ and
$\max_{a\in U_h(v)}z\cdot a$. For small fixed $t_0>0$, $P(h+tz)$
interpolates between $A$ and $P(h+t_0z)$ by Minkowski addition on
$[0,t_0]$. Applying~\eqref{eq:hadamard} as in~\eqref{eq:support-derivatives}
and reversing $z$ for the other side gives
\[
 D_z^+F(h)=D_z^-F(h)=\int z\cdot a(v)\,d\rho_p(A)(v).
\]
The dilation comparison from $\min_i h_i>0$ gives a local Lipschitz bound
for $F$, hence equicontinuity of its difference quotients in unit
directions. Compactness of the unit sphere gives differentiability with
gradient $\int a\,d\rho_p(A)$.

At this interior constrained maximum $\nabla F(h)=c(m_i)_i$. Pairing with
$h$ gives $c=q\CP(A)>0$ by homogeneity. A redundant index would have zero
derivative, contradicting $cm_i>0$. All constraints therefore define facets,
$I_\mu(A)=1$, and the gradient is $\lambda_p(A)$ by
\eqref{eq:support-derivatives} and the lift representation. Since the
measure is homogeneous of degree $q-1>0$, $P_p=c^{-1/(q-1)}A$ has the
required weights.

For any $L$ with $I_\mu(L)=1$, translate it to contain zero and enclose it
using the right sides $h_L(u_i)$ in the simplex. Monotonicity gives
$\CP(A)\ge\CP(L)$. By~\eqref{eq:scalar-bound} every limit of normalized
maximizers maximizes $J_k$. Apply Proposition~\ref{proposition:inverse}
and note that $c^{-1/(q-1)}$ tends to the scale factor there.
\end{proof}
For $n>d$, uniqueness up to translation in Theorem~\ref{theorem:prescription}
remains open. The capacitary Minkowski inequality compares projections
separately. The question calls for an equality criterion for the average.

\begin{theorem}\label{theorem:local-prescription}
Suppose every $n-k$ facet normals incident at each vertex of $P$ are independent. For every $b\in W(P)$
and all $p>1$ sufficiently close to one there exist $P_p\to P$ with the same facet normals and
$\lambda_p(P_p)=b$.
\end{theorem}
\begin{proof}
Take a small closed ball about zero in
\[
 E=\{x\in\R^N:b\cdot x=0,\ \textstyle\sum_i x_i u_i=0\}.
\]
Each facet of $P(h+x)$ persists, since we can move a relative interior
point along its normal without losing the other strict inequalities.
For small $x$ the active set of each new vertex is contained in that of
an original vertex. Otherwise, along a sequence with the same offending
set we obtain a common point of the original facets. Any vertex of their
intersection contradicts the choice of this set. Hence every $s$-face
cone remains simplicial.

The unique maximum of $J_k(P(h+x))$ occurs at zero by $b\cdot(h+x)=sJ_k(P)$
and~\eqref{eq:endpoint-support}. Equality forces translation by the equality case for $\Theta_k(P)$ and
the second constraint excludes translations since $\sum_i u_i\otimes u_i$ is invertible. Uniform
convergence gives maximizers $x_p\to0$ of $\CP$ eventually in the relative interior. Differentiability
yields
\[
 \lambda_p(P(h+x_p))=a_p b+(y_p\cdot u_i)_i.
\]
Balance gives $y_p=0$. Pairing with $h+x_p$ gives $a_p=q\CP(P(h+x_p))/(sJ_k(P))\to1$. Rescale by $a_p^{-1/(q-1)}$.
\end{proof}

\subsection{Selection on the faces of the weight polytope}
Fix $P=P(h)$ and $p_j\to1^+$. Let $\mathcal R(P)$ be the set of limits
of $\lambda_{p_j}(P(h_j))$ with $h_j\to h$ and fixed normals, suppressing
the sequence in the notation. By Lemma~\ref{lemma:weak-limits},
$\mathcal R(P)\subset W(P)$. We can describe its intersection with
$A_*=A_P(\rho_*(P))$ exactly.

\begin{theorem}\label{theorem:faces}
The set $A_*$ is a polytope. For every nonempty face $H$ of $A_*$, including $A_*$ itself, $\mathcal
R(P)\cap\ri H$ consists of a single point independent of the sequence $p_j$. In particular
\[
 \mathcal R(P)\cap\ri A_*=\{\M(P)\}.
\]
Recovery of all of $W(P)$ with fixed normals requires $V_{k+1}=\{0\}$.
\end{theorem}
\begin{proof}
Rescale $z$ by a positive factor so that $R=P(h+z)$ is close to $P$.
For $0<t\le2$ the affine slacks nonzero at $h$ retain their signs and
the others are linear in $t$. Hence the fan of $P(h+tz)$ is constant
on this interval and
\begin{equation}\label{eq:refinement}
 h_R-h_P=g_z,\qquad U_R(v)=\{a\in U_P(v):z\cdot a=g_z(v)\}.
\end{equation}
Indeed, for an optimizer at $t=1$, the affine function $a\cdot(h+tz)$
majorizes the affine support value on $[0,2]$. Since they agree at an
interior point, they agree throughout.

Write $Q=P_D$. Every facet normal of $Q$ remains one of $R_D$ since $R_D$ is the Minkowski average of
$Q$ and $P(h+2z)_D$. Put $T^R=T^R_\Flag$ and
\[
 w(z)=\ck\mathbb E T^R M_Q,\qquad H_z=\{b\in A_*:z\cdot b=\min_{a\in A_*}z\cdot a\}.
\]
By~\eqref{eq:refinement}, $H_z$ consists of integrals of selections
of $U_R(v)$ against $\rho_*(P)$. Conditioning on the input direction
shows that $w(z)\in H_z$. The lift depends only on the fan of $R$, so
$w(z)$ takes finitely many values. Every linear functional attains its
minimum at one of them. Thus $A_*$ is their convex hull. Integrating
one measurable selection per refined fan against $\Theta_k(P)$ proves
in the same way that $W(P)$ is a polytope.

To show that $w(z)\in\ri H_z$, suppose $w(z)\in H_y$ and rescale $y$
as above. For almost every $D$ each facet normal $v$ of $Q$ is a facet
normal of $R_D$. By Lemma~\ref{lemma:positive-splitting} the conditional
mean of $T^R\delta_v$ given $D$ has all incident coefficients positive
and hence lies in $\ri U_R(v)$. The affine function
$a\mapsto y\cdot a-g_y(v)$ is nonnegative on $U_R(v)$. Integrating its
conditional mean against $M_Q$ and flag probability and multiplying
by $\ck$ gives
\[
 y\cdot w(z)-\int g_y\,d\rho_*(P)=0.
\]
Thus for $\rho_*(P)$-almost every $v$ this affine function vanishes
at a relative interior point and hence throughout $U_R(v)$. It follows
that $U_R(v)\subset U_{P(h+y)}(v)$ almost everywhere and $H_z\subset H_y$.
Every face containing $w(z)$ contains $H_z$, as required.

If $H_z=H_y$, reversing the inclusion gives equal representation sets
almost everywhere. Since each ray occurs with positive coefficient in
some representation, the sets determine the same cone $C=N_R(F_R(v))$.
For any flag space $E$ containing $v$ we have
\[
 F_{R|E}(v)=F_R(v)|E,\qquad
 N_{R|E}(F_{R|E}(v))=N_R(F_R(v))\cap E.
\]
Indeed, for $u\in E$ the value of $u\cdot x$ is unchanged by projecting
$x$ onto $E$. Thus $u$ attains its maximum on $R|E$ at every point of $F_R(v)|E$ exactly
when it does so on $R$ at every point of $F_R(v)$. For each new ray
direction $v'$ in $C\cap E$, normal fan duality identifies $N_R(F_R(v'))$
with the smallest face of $C$ containing $v'$.
Iterating the identities along the flag therefore gives the same
splittings for both representation sets. Hence $w(z)=w(y)$.
Every nonempty face occurs, and $w(0)=\M(P)$.

To realize $w(z)$, first let $t\downarrow0$ along $P(h+tz)$ at fixed $p$.
For almost every $D$ the projected facet normals belong to the fixed
finite list for $R_D$, so weak continuity implies convergence in total
variation to $\nu_p(Q)$. The lift is $T^R$ for $t>0$. By the uniform
mass bound the limit is $\ck\mathbb E T^R\nu_p(Q)$, which tends to $w(z)$
as $p\downarrow1$. Choose $t$ diagonally along the prescribed sequence.

Conversely let $\lambda_{p_j}(P_j)\to b\in A_*$, $P_j=P(h_j)$, $h_j\to h$. Pass to a subsequence with
constant fan and choose $R=P(h+z)$ from it close to $P$. Put $\xi_{j,D}=\nu_{p_j}((P_j)_D)$. The
projected fan and lift agree almost surely with those of $R$. By~\eqref{eq:refinement},
\begin{equation}\label{eq:selected-pairing}
 z\cdot\lambda_{p_j}(P_j)=\ck\iint g_z\,d\xi_{j,D}\,dD.
\end{equation}
For almost every $D$, each cluster point $\xi$ belongs to $\E_k(Q)$ in dimension $d$ by
Lemma~\ref{lemma:weak-limits} and is supported on facet normals of $R_D$. We claim
\[
 \int g_z\,d\xi\le\int g_z\,dM_Q,\qquad\text{with equality only for }\xi=M_Q.
\]
By Lemma~\ref{lemma:kernel} the kernel from $\Theta_{d,k}(Q)$ to $\xi$
sends almost every source direction into the closed ridge arc containing
it. Split each output direction between the endpoints $v_-,v_+$ of
that arc, leaving shared endpoints fixed. The vector moment determines
the two coefficients uniquely at each source, so the result is $M_Q$.
This splitting preserves the pairing with $h_Q$. At an interior direction
$v=a_-v_-+a_+v_+$ both coefficients are positive and
\[
 h_{R_D}(v)\le a_-h_{R_D}(v_-)+a_+h_{R_D}(v_+).
\]
Equality would put $F_{R_D}(v)$ in the intersection of two supporting
hyperplanes with independent normals. This is impossible for a facet.
Equality of the integrated pairings therefore excludes every interior
direction from the finite support of $\xi$. The splitting then fixes
$\xi$, so $\xi=M_Q$. The claim follows from $g_z|_D=h_{R_D}-h_Q$.

The uniformly bounded $a_j(D)=\int g_z\,d(M_Q-\xi_{j,D})$ have nonnegative lower limit almost
everywhere. By~\eqref{eq:selected-pairing},
\[
 \ck\lim_j\int a_j(D)\,dD=\min_{a\in A_*}z\cdot a-z\cdot b\le0.
\]
Dominated convergence gives $\int a_j^-\,dD\to0$. Since
$\int a_j^+\,dD=\int a_j\,dD+\int a_j^-\,dD$, the inequality also forces
$\int a_j^+\,dD\to0$. Pass to a subsequence on which $a_j(D)\to0$ almost
everywhere. For each such generic $D$, the equality case identifies
every cluster point of $\xi_{j,D}$ with $M_Q$. The common finite support
on the facet normals of $R_D$ upgrades this to total variation convergence.
The common inball and outer radius bound both masses and lift norms.
Dominated convergence after applying $T^R$ yields $b=w(z)$.

If $V_{k+1}\ne\{0\}$, choose $z\notin V_{k+1}^\perp$. The strict middle
inequalities in~\eqref{eq:strict-gaps} force $A_*$ to have positive
dimension. Only $\M(P)$ is attainable in its relative interior, so
recovery fails for some weights in $W(P)$.
\end{proof}
If $V_{k+1}=V_k\ne\{0\}$, $A_*$ and $W(P)$ have the same affine hull since their constant functional
directions are $V_{k+1}^\perp$ and $V_k^\perp$. Thus $\M(P)$ is isolated in $\mathcal R(P)$ while every
vertex of $A_*$ is attainable, proving disconnectedness.

\subsection{The dimension threshold and two pyramidal examples}\label{sec:pyramids}
For $n-k\le3$, Theorem~\ref{theorem:local-prescription} applies to every
polytope. Any three distinct extreme rays of a pointed cone are independent,
since a pointed plane cone has at most two extreme rays. To see what
changes at $n-k=4$, take the following pyramid and its product with a box.
\[
 A=\conv\big(([-1,1]^2\times\{0\})\cup\{e_3\}\big)-\tfrac12 e_3,\qquad
 P=A\times[-1,1]^{n-3}=P(h).
\]
The apex is $a=e_3/2$. Number the lateral normals
\[
 u_1=(e_3+e_1)/\sqrt2,\quad u_2=(e_3-e_1)/\sqrt2,\quad
 u_3=(e_3+e_2)/\sqrt2,\quad u_4=(e_3-e_2)/\sqrt2.
\]
Take $z=(1,1,-1,-1,0,\ldots,0)$ and $P_t=P(h+tz)$. Interchanging the first two coordinates sends $P_t$
to $P_{-t}$. The box contributes independent normals in an orthogonal summand. Only the apex of $A$ has
a nonsimplicial cone, with relation $u_1+u_2=u_3+u_4$. Thus $V_j=\R z$ for $0\le j\le n-3$ and
$V_j=\{0\}$ otherwise.

At the threshold $n-k=3$ take $n=4$, $k=1$. Since $V_2=\{0\}$,
differentiability and symmetry imply
$\left.\frac d{dt}\right|_{t=0}\MC_{p,1}(P_t)=0$ for $1<p<2$.
At the endpoint $D_z^+J_1(P)=-\gamma$ and $D_z^-J_1(P)=\gamma$, where
\begin{equation}\label{eq:pyramid}
 \gamma=\gamma_4=4\sqrt2\,\pi\left(\frac1{\sqrt3}-\frac12\right).
\end{equation}
Only $F=\{a\}\times[-1,1]$ contributes to the gap. On $\Gamma_F$, $u=(x,y,w,0)$ satisfies
$w\ge|x|+|y|$. Its coefficients satisfy $c_1-c_2=\sqrt2 x$, $c_3-c_4=\sqrt2 y$, $\sum_{i=1}^4
c_i=\sqrt2 w$. Thus $G_z-g_z=2\sqrt2(w-|x|-|y|)$. Since $|F|=2$, symmetry yields
\[
 \gamma=2\sqrt2\int_{\Gamma_F}(w-|x|-|y|)\,d\HH^2(u).
\]
The first quadrant triangle has inward conormals $e_1,e_2,(-e_1-e_2+e_3)/\sqrt3$ with respective side
lengths $\pi/4,\pi/4,\pi/3$. The divergence theorem on its cone truncated by the unit ball gives the
integral of $u$ as half the sum of conormals weighted by side lengths. Pair with $-e_1-e_2+e_3$ and
multiply by four to obtain~\eqref{eq:pyramid}. Theorem~\ref{theorem:quotient-limits} gives the
intervals $[-\gamma,0]$ and $[0,\gamma]$.

For $n-k\ge4$, $A_*$ is a nondegenerate segment. Only its endpoints
and midpoint are attainable within the segment.

\begin{proposition}\label{proposition:disconnected}
Let $n-k\ge4$ and take the product $P$ above. Put $\beta=-\int g_z\,d\rho_*(P)$ and
$\gamma=-D_z^+J_k(P)$. Then $0<\beta<\gamma$. The map $b\mapsto z\cdot b$ identifies $W(P)$ with
$[-\gamma,\gamma]$. For any prescribed $p_j\to1^+$, the image of $\mathcal R(P)$ is
\begin{equation}\label{eq:disconnected}
 [-\gamma,-\beta]\cup\{0\}\cup[\beta,\gamma].
\end{equation}
\end{proposition}
\begin{proof}
Here $V_k=V_{k+1}=\R z$. Differences of weights in $W(P)$ lie in $V_k$, giving injectivity. By symmetry
and the derivative formulas,
\[
 z\cdot W(P)=[-\gamma,\gamma],\quad z\cdot A_*=[-\beta,\beta],\quad z\cdot\M(P)=0.
\]
Use~\eqref{eq:strict-gaps} for strictness. Lemma~\ref{lemma:weak-limits} places every limit in $W(P)$
and Theorem~\ref{theorem:faces} excludes nonzero coordinates in $(-\beta,\beta)$.

For the converse it suffices to vary $t$ along $P_t$. Its lateral inequalities are
\[
 |x|+w\le\tfrac12+\sqrt2t,\qquad |y|+w\le\tfrac12-\sqrt2t.
\]
For small $0<t<t_0$ the apex opens into a segment parallel to $e_1$.
Three lateral facets meet at each endpoint. The product is simple and
its fan is constant. Since the path is Minkowski linear,
\eqref{eq:support-derivatives} gives
$L_p(t)=z\cdot\lambda_p(P_t)=\int g_z\,d\rho_p(P_t)$. Weak continuity
implies continuity in $t$ and $L_p(0+)=D_z^+\CP(P)$. For fixed $t>0$,
simplicity and Proposition~\ref{proposition:polytope-limits} yield
$L_p(t)\to(d/dt)J_k(P_t)$. The polynomial dependence on $t$ allows a
diagonal choice $s_j\to0^+$ with $L_{p_j}(s_j)\to-\gamma$.
Choose $0<r_j<s_j$ with $|L_{p_j}(r_j)-L_{p_j}(0+)|<1/j$.
Then $L_{p_j}(r_j)\to-\beta$. Continuity supplies the intermediate
limits, reflection supplies their negatives, and $t=0$ gives zero.
The common inball and contact bound the masses, so compactness and
injectivity imply convergence of the weight vectors.
\end{proof}
\begin{remark}\label{remark:endpoints}
For $m=n-3$, $l=m-k\ge1$ the outer endpoints of~\eqref{eq:disconnected} have magnitude
\[
 \gamma=2^k\binom mk\frac{\kappa_l}{l+2}\gamma_4.
\]
The contributing faces are $\{a\}\times F$ with $F$ a box $k$-face. For each choice of free coordinates
sum over the remaining signs. The combined patches have $u=(\sqrt{1-|y|^2}\,v,y)$ with $v$ in the
spherical apex cone and $y\in B^l$, suppressing zero coordinates. The surface element is
$\sqrt{1-|y|^2}\,d\HH^2(v)\,dy$ and the gap acquires the same factor by homogeneity. Use $|F|=2^k$ and
$\int_{B^l}(1-|y|^2)\,dy=2\kappa_l/(l+2)$. By Theorem~\ref{theorem:recovery}, vanishing perturbations
of the normals restore the entire segment at fixed facet count.
\end{remark}

Theorem~\ref{theorem:faces} determines $\mathcal R(P)\cap A_*$ for
every polytope. When $W(P)$ has dimension greater than one, how can
one characterize $\mathcal R(P)\setminus A_*$?

\section{General convex bodies and stability}\label{sec:lifting}

\subsection{Uniqueness of the lifted limit}
Translate $K$ so that $aB\subset K\subset RB$, $a>0$. The construction
in Section~\ref{sub:polar-lift} defines $\M(K)$ directly
by~\eqref{eq:polar-lifts}. We identify the weak limit of $\lambda_p(K)$ when
the extreme points of the polar form a closed set and the relevant
faces are simplices.

\begin{proposition}\label{proposition:polar}
If $\ext K^\circ$ is closed and $\Phi_{K^\circ}(\widehat u_K)$ is a simplex for $\Theta_k(K)$-almost
every $u$, then $\lambda_p(K)\wto\M(K)$ as $p\downarrow1$.
\end{proposition}
\begin{proof}
By the mass bound and Lemma~\ref{lemma:weak-limits}, every weak limit
belongs to $\E_k(K)$. Both the limit and $\M(K)$ are carried by the
closed radial image of $\ext K^\circ$. For either measure, the kernel
$Q_u$ in Lemma~\ref{lemma:kernel} satisfies
$\int h_K(v)\,dQ_u(v)=h_K(u)$ almost everywhere by contact. Push the probability
\begin{equation}\label{eq:probability}
 \frac{h_K(v)}{h_K(u)}\,dQ_u(v)\qquad\text{under}\qquad v\mapsto\widehat v_K
\end{equation}
to the polar. Its barycentre is $\widehat u_K$ by the first moment
condition. If the barycentre lies on the relative boundary, a supporting
affine functional attains its maximum there and hence almost surely.
Restricting to the resulting exposed face reduces the dimension. Repeating
until the barycentre lies in the relative interior places the probability
on $\Phi_{K^\circ}(\widehat u_K)$.

Almost every conditional probability is carried by extreme points,
since both original measures are carried by the radial image of
$\ext K^\circ$. On a simplex face these are its vertices. The barycentre
determines their weights uniquely. Inverting the radial map and the
positive factor in~\eqref{eq:probability} recovers $Q_u$ almost everywhere,
so the two measures coincide.
\end{proof}
For example, intersect finitely many $C^1$ convex bodies with a common
interior point and independent active normals at every boundary point.
The polar is the convex hull of the individual polars. Each exposed face
is the simplex of normalized active normals at the contact point.
The extreme points form a finite union of continuous images of compact
contact sets, so Proposition~\ref{proposition:polar} applies.

\subsection{Bounds for direct limits}
For a body $Q$ in dimension $d$ denote the second measure of~\eqref{eq:polar-lifts} by $\M_{d,k}(Q)$.
Define the upper comparison measure by
\[
 \rho_*(K)=\ck\int_{\Gr(n,d)}\M_{d,k}(K_D)\,dD.
\]
\begin{lemma}\label{lemma:maximal}
In dimension $d=k+2$ every $\xi\in\E_k(Q)$ satisfies $\xi\preceq\M_{d,k}(Q)$.
\end{lemma}
\begin{proof}
By~\eqref{eq:projection}, $\Theta_{d,k}(Q)$ is proportional to the
hyperplane mean of ordinary area measures. The section argument gives
$\dim\Phi_{Q^\circ}(\widehat u_Q)\le1$ almost everywhere for this measure.
On that face take the probability in~\eqref{eq:probability} for $\xi$.
By convexity, the mean of $h_L$ cannot exceed the linear interpolation
of its endpoint values at $\widehat u_Q$. Multiplying by $h_Q(u)$
bounds $\int h_L\,dQ_u$ by the pairing with the lift in~\eqref{eq:polar-step},
which depends only on $Q,u$. Integration proves the claim. On singleton
faces the comparison is an equality.
\end{proof}
\begin{theorem}\label{theorem:bounds}
Let $p_j\to1^+$ be prescribed and let bodies $A_j$ converge to a full-dimensional $K$. Every weak limit
$\tau$ of $\rho_{p_j}(A_j)$ satisfies
\[
 \Theta_k(K)\preceq\tau\preceq\rho_*(K),\qquad I_\tau(K)=sJ_k(K).
\]
If $n>d$ every such limit is nonatomic. The lower bound is always attained. If $\ext((K_D)^\circ)$ is
closed for almost every $D$, in particular for polytopes, the upper bound is attained with $A_j=K$. In
this case the masses of weak cluster points as the approximations vary fill
\[
 [\Theta_k(K)(\Sn),\rho_*(K)(\Sn)],
\]
and each endpoint mass determines its measure uniquely.
\end{theorem}
\begin{proof}
Lemma~\ref{lemma:weak-limits} gives the lower bound and contact. After translation all projections have
common inner and outer radius bounds for large $j$. For fixed $D$ each cluster point of
$\nu_{p_j}((A_j)_D)$ belongs to $\E_k(K_D)$ in dimension $d$. By the mass bound and
Lemma~\ref{lemma:maximal},
\[
 \limsup_j I_{\nu_{p_j}((A_j)_D)}(L_D)\le I_{\M_{d,k}(K_D)}(L_D).
\]
Reverse Fatou gives the upper bound. Under the closedness hypothesis
Proposition~\ref{proposition:polar} applies in dimension $d$ almost surely since the relevant polar
faces have dimension at most one. Dominated convergence gives the upper endpoint.

For $n>d$ and open spherical caps $U(u,\theta)$, $0<\theta<\pi/2$,
\[
 \rho_{p_j}(A_j)(U(u,\theta))\le C\,\mathbb P\{|\operatorname{pr}_{D^\perp}u|<\sin\theta\}
 \le C'\theta^{n-d}
\]
by the beta law of the squared projection with parameters $(n-d)/2,d/2$. The estimate passes to weak
limits on open caps.

For $\epsilon>0$ and smooth $f$, both $h_{K+\epsilon B}\pm tf$ are
support functions for small $t>0$. Comparison and contact force equality
on $f$, so $\E_k(K+\epsilon B)$ is a singleton. Lemma~\ref{lemma:weak-limits}
and weak continuity of the area measures allow a diagonal choice
$\epsilon_j\to0^+$ for which $A_j=K+\epsilon_j B$ attains the lower endpoint.
For fixed $p_j$, weak continuity and the uniform bound make
$t\mapsto\rho_{p_j}(K+tB)(\Sn)$ continuous. If $K$ attains the upper
endpoint, interpolation on $[0,\epsilon_j]$ and compactness give every
intermediate mass. Ordered measures of equal mass agree on $b\pm f$ for
smooth $f$ and large $b$, and hence coincide.
\end{proof}
For $n=d$ the lift is trivial, so Theorem~\ref{theorem:recovery} realizes
every member of $\E_k(K)$ as a direct limit. For $n>d$ the mass interval
leaves open which intermediate measures occur. Even on a polytope one
must account for compatibility of the splittings across projections.

\subsection{Stability for bodies with a ball summand}
In the bounded Lipschitz distance $d_{\rm BL}$ we bound both the supremum
norm and the Lipschitz constant for chord distance by one. For classical
support measures see \cite{HS}.

\Needspace{8\baselineskip}
\begin{theorem}\label{theorem:stability}
Let $K=M+rB$ with $M\in\K^n$, $r>0$. For a body $A$ put $z=d_H(A,K)+\Delta_\delta$. If $z$ is sufficiently small,
\begin{equation}\label{eq:stability}
 d_{\rm BL}(\mu,\Theta_k(K))\le C\sqrt z\qquad(\mu=\rho_p(A)\text{ or }\lambda_p(A)).
\end{equation}
The constant depends only on $n,k,K,r$. The exponent of the Hausdorff error is optimal for both
measures even at the unit ball.
\end{theorem}
\begin{proof}
Translate $M$ to contain zero. For $X$ near $K$, projections of $A,K,X$ have common inner and outer
ball bounds. Take any positive $\mu$ with $\rho_p(A)\preceq\mu$ and $I_\mu(A)=q\CP(A)$. Its mass is
bounded and $I_\mu(K)=sJ_k(K)+O(z)$ by~\eqref{eq:scalar-bound}. Writing $S_D$ for surface area in $D$,
\eqref{eq:capacitary-minkowski} and~\eqref{eq:scalar-bound} give
\begin{equation}\label{eq:stability-comparison}
 \begin{aligned}
 I_\mu(X)&\ge\ck\int q\pcap_p(A_D)^{1-1/q}\pcap_p(X_D)^{1/q}\,dD\\
 &\ge\ck\int sS_D(K_D)^{1-1/s}S_D(X_D)^{1/s}\,dD-Cz.
 \end{aligned}
\end{equation}
Here Steiner's formula gives $|S_D(A_D)-S_D(K_D)|\le C d_H(A,K)$.
On compact positive intervals the powers and their first derivatives
in both base and exponent are uniformly bounded.

Extend an admissible test $f$ to a Lipschitz function on $\R^n$, convolve at scale $\epsilon$ and
restrict to $\Sn$. The resulting smooth $g$ satisfies
\[
 \|g-f\|_\infty\le C\epsilon,\qquad\|g\|_{C^1}\le C,\qquad\|\nabla^2g\|_\infty\le C/\epsilon.
\]
For $|\tau|\le t=cr\epsilon$ with small $c$, $\tau\nabla^2g+(r+\tau g)\operatorname{Id}\ge0$ on the
sphere, so $h_K+\tau g=h_M+(r+\tau g)$ is the support function of a body $X_\tau$.

Write $Y=(X_\tau)_D$, $B_D=B\cap D$, and restrict $g$ to the sphere
in $D$. We need bounds on the first two derivatives of $S_D((X_\tau)_D)$
independent of $D$ and $\epsilon$. The first derivative,
$\int g\,d\Theta_{d,k}(Y)$, is bounded by the common outer radius
and~\eqref{eq:first-variation}. By multilinearity on differences of
support functions the second derivative is
$d\,s(s-1)V_D(g,g,Y[s-2],B_D)$. Mixed volume symmetry lets us estimate
this expression using only the $C^1$ norm of $g$, avoiding an
$\epsilon$-dependent Hessian bound.

First suppose $Y$ is of class $C^2_+$. Put $H(f)=\nabla^2 f+f\operatorname{Id}$
on the sphere in $D$. Fix $s-2$ copies of $H(h_Y)$ and one identity
in the mixed discriminant, and let $T$ be the positive semidefinite
matrix representing the free slot. With $\sigma_D$ ordinary spherical
area, the mixed area density and symmetry give
\[
 \int\tr(T H(g^2))\,d\sigma_D=\int g^2\tr(T)\,d\sigma_D.
\]
Since $H(g^2)=2gH(g)-g^2\operatorname{Id}+2\nabla g\otimes\nabla g$,
\[
 d\,V_D(g,g,Y[s-2],B_D)=\int(g^2\tr(T)-\langle T\nabla g,\nabla g\rangle)\,d\sigma_D.
\]
Its absolute value is at most $C\int\tr(T)\,d\sigma_D=Cd\,V_D(B_D[3],Y[s-2])$, uniformly bounded by
monotonicity. Approximation at fixed $g$ extends this bound to general $Y$.

Including the factor $\ck$, the second integral in~\eqref{eq:stability-comparison}
has value $sJ_k(K)$ and derivative $\int g\,d\Theta_k(K)$ at zero
by~\eqref{eq:projection}. Its second derivative is uniformly bounded.
Test at $\tau=\pm t$, subtract the contact estimate and replace $g$ by $f$
to obtain
\[
 \left|\int f\,d(\mu-\Theta_k(K))\right|\le C(\epsilon+t+z/t).
\]
Choosing $\epsilon=\sqrt z$ gives~\eqref{eq:stability}.

To prove sharpness, take a maximal angularly $\epsilon$-separated set $U\subset\Sn$ and
$P=\bigcap_{u\in U}\{x:x\cdot u\le1\}$. Then $B\subset P\subset(\sec\epsilon)B$ and $|U|\le
C\epsilon^{1-n}$. Both measures are carried by $Z=\bigcup_{\dim G=s}\Gamma_G$, since $U\subset Z$ and
almost every projected facet comes from an $s$-face. Each patch lies in a great subsphere of dimension
$\ell=n-d$ with diameter at most $2\epsilon$. For $x\in G$, $v\in\Gamma_G$, $x\cdot
v=h_P(v)\ge1$ puts $v$ within angle $\epsilon$ of $x/|x|$. Thus the incident facet normals lie in a cap
of radius $2\epsilon$ about any one of them. Separation bounds their count in terms of $n$. Since they
determine $G$, at most $C|U|$ such faces occur. Cover each patch by $Cb^{-\ell}$ caps of radius
$b\epsilon$, $0<b<1$. The spherical area of the $b\epsilon$-neighbourhood of $Z$ is at most
$Cb^{n-1-\ell}$. Fix small $b$. Testing with Euclidean distance to $Z$ truncated at one and using that
$\Theta_k(B)$ is proportional to spherical area gives
\[
 d_{\rm BL}(\mu,\Theta_k(B))\ge c\epsilon\qquad(\mu=\rho_p(P)\text{ or }\lambda_p(P)).
\]
Since $d_H(P,B)=O(\epsilon^2)$ and we may take $\Delta_\delta$ arbitrarily
small compared with $\epsilon^2$, no larger geometric exponent is possible.
\end{proof}

For fixed $A=K$ the optimal rate in $p-1$ in
Theorem~\ref{theorem:stability} remains open.

\section{Boundary layers and capacity asymptotics}\label{sec:layer}
The column test in Lemma~\ref{lemma:uniform-polytope} changes on the
scale $\sqrt\delta$ normal to a facet. Its optimal width determines
the order-$\delta$ term in Theorem~\ref{theorem:expansion} and the
limiting energy density. The resulting estimate also enters the proof
of Theorem~\ref{theorem:selection}. We work in dimension $d$, denote
exterior distance by $l$ and take facet derivatives in the affine hull.

\subsection{A singular Dirichlet problem}
Write $H_0^1(F)=H_0^1(\ri F)$. As in the singular Dirichlet and logarithmic
minimization problems of \cite{CRT,EP}, consider
\begin{equation}\label{eq:facet-functional}
 \mathcal J_F(b)=\int_F\left(\tfrac12|\nabla b|^2-\log b\right)dy,\quad
 b\in H_0^1(F),\quad b>0\ \text{a.e.}
\end{equation}
\begin{lemma}\label{lemma:facet}
The unique minimizer $g=g_F$ is smooth and positive in $\ri F$ and satisfies
\[
 -\Delta g=1/g,\qquad \int_F|\nabla g|^2\,dy=|F|,\qquad \log g\in L^1(F).
\]
Moreover
\begin{equation}\label{eq:supersolution}
 \int_F\nabla g\cdot\nabla v\,dy\ge\int_F v/g\,dy\qquad(0\le v\in H_0^1(F)).
\end{equation}
\end{lemma}
\begin{proof}
The distance to the relative boundary has finite energy by the inner
parallel estimate in Lemma~\ref{lemma:uniform-polytope}. Coercivity follows
from Poincar\'e's inequality and $\log^+ b\le b$. A minimizing subsequence
converges weakly in $H_0^1$, strongly in $L^2$ and almost everywhere.
The positive logarithms are uniformly integrable. Applying Fatou's lemma
to $(-\log b)_+$, with value $+\infty$ at zero, gives a minimizer $g$
positive almost everywhere with integrable logarithm. Strict convexity
ensures uniqueness. Differentiation of $\mathcal J_F(cg)$ at $c=1$ yields
$\int_F|\nabla g|^2=|F|$. For $0\le v\in H_0^1(F)$ minimality gives
\[
 \int_F\frac{\log(1+\tau v/g)}{\tau}\,dy
 \le \int_F\nabla g\cdot\nabla v\,dy+\frac{\tau}{2}\int_F|\nabla v|^2\,dy
 \qquad(\tau>0).
\]
As $\tau\downarrow0$ the integrand on the left increases to $v/g$.
Monotone convergence proves~\eqref{eq:supersolution} and the finiteness
of its right side.

On $B_\rho(y_0)\Subset\ri F$ the function $w=a_0(\rho^2-|y-y_0|^2)/\rho$ satisfies $-\Delta w\le1/w$
for $0<a_0\le(2(d-1))^{-1/2}$. Use $(w-g)_+$ extended by zero in~\eqref{eq:supersolution}. On
$\{w>g\}$, $1/w\le1/g$, so $\|\nabla(w-g)_+\|_2=0$. This local lower bound permits two-sided compactly
supported variations. Interior regularity for bounded right side and bootstrapping give the equation
and smoothness.
\end{proof}

\subsection{Expansion with moving facets}
Let $Q$ be a full-dimensional polytope given by irredundant inequalities.
Form $Q_t$ by keeping the normals fixed and letting the right sides tend
to those of $Q$ as $t\to0$. The combinatorial type may change.
Translate $F_t$ normally onto the plane of $F$. At any fixed relative
interior point of $F$ the remaining inequalities have positive slacks,
fixed linear parts and convergent constants. Thus every facet persists,
and $F_t$ lies between dilates of $F$ of factors $1\pm o(1)$ about that point.

\begin{theorem}\label{theorem:moving-facets}
In the joint limit $\delta\downarrow0$, $t\to0$,
\begin{equation}\label{eq:moving}
 \delta^{\delta/2}\pcap_p(Q_t)=S(Q_t)+\delta\LL(Q)+o(\delta),\qquad
 \LL(Q)=\sum_F\int_F\log(c_0/g_F)\,dy.
\end{equation}
\end{theorem}
\begin{proof}
For the upper bound identify the planes of $F_t$ and $F$ by normal
translation. Fix $0\le\psi\in C_c^\infty(\ri F)$ and $\epsilon>0$.
Let $\varrho_t$ denote distance to the relative boundary in $F_t$
and set $b_t=\psi+\epsilon\varrho_t$. For small $t$ we have
$\supp\psi\subset\ri F_t$. With $\phi(z)=c_0e^{-z^2/2}$ for $z\ge0$,
define on each exterior column
\[
 W(y+lv_F)=\int_{l/(\sqrt\delta b_t(y))}^\infty\phi(z)\,dz.
\]
Extend $W$ by one on $Q_t$ and by zero elsewhere. For $l$ bounded
away from zero the Gaussian decay controls inverse powers of $b_t$
at the sides, so $W$ is locally Lipschitz off the skeleton. At fixed
$p,t$ a cutoff at large distance costs vanishing energy by the Gaussian
tail. The cutoff near the skeleton in Lemma~\ref{lemma:uniform-polytope}
also costs vanishing energy since $p<2$.

In a column write $z=l/(\sqrt\delta b_t(y))$. Almost everywhere we have
\[
 -\partial_l W=\frac{\phi(z)}{\sqrt\delta b_t},\qquad
 \nabla_F W=\frac{z\phi(z)}{b_t}\nabla b_t .
\]
After the substitution $l=\sqrt\delta b_t(y)z$, the column energy
multiplied by $\delta^{\delta/2}$ is
\[
 \begin{aligned}
 E_t(\delta)&=\int_{F_t}\int_0^\infty b_t^{-\delta}\phi(z)^{1+\delta}
 (1+\delta z^2|\nabla b_t|^2)^{(1+\delta)/2}\,dz\,dy\\
 &=|F_t|+\delta\big[\mathcal J_{F_t}(b_t)+(\log c_0-\tfrac12)|F_t|\big]
 +O_{\psi,\epsilon,Q}(\delta^2).
 \end{aligned}
\]
Here we used $\int_0^\infty\phi=\int_0^\infty z^2\phi=1$. Since $\nabla b_t$ is
uniformly bounded, the second derivative in $\delta$ is dominated by
a Gaussian times a polynomial in $z$ times
$C(1+b_t^{-1/2})(1+|\log b_t|^2)$. The estimate
$|\{\varrho_t<r\}|\le Cr$ ensures uniform integrability.

On $\ri F$, $\varrho_t$ is the minimum of finitely many affine distances
with fixed gradients and convergent constants. Distinct limiting affine
functions tie only on null sets, and identical ones have the same
gradient. Thus the distances and their gradients converge almost everywhere.
Extending the integrands by zero, we obtain convergence of the first-order
coefficient by uniform integrability.

With $\epsilon$ fixed, approximate $g_F$ in $H_0^1$ by nonnegative
$\psi$ in $C_c^\infty(\ri F)$, passing to a subsequence converging almost
everywhere. The negative part of $\log b_0$ is bounded by
$(-\log(\epsilon\varrho_0))_+$ and the positive part is uniformly
integrable by the $L^2$ bound. We may then let $\epsilon\downarrow0$
since $\log g_F\in L^1$. By Lemma~\ref{lemma:facet},
$\tfrac12\int_F|\nabla g_F|^2$ cancels $|F|/2$. Summing over facets gives
\[
 \limsup_{\delta\downarrow0,\ t\to0}
 \frac{\delta^{\delta/2}\pcap_p(Q_t)-S(Q_t)}{\delta}\le\LL(Q).
\]

For the lower bound we construct a field with nonnegative distributional
divergence. On each facet plane take the chosen interior point as origin.
Fix $\lambda>1$ and put
\[
 b(y)=\lambda g_F(y/\lambda),\qquad \ell(y)=\log(c_0/b(y)).
\]
For small $t$ the translated facets $F_t$ lie in a compact subset of
the enlarged facet. There $b$ is smooth, bounded away from zero and
satisfies $-\Delta b=1/b$. Write $x=y+lY$ with $y=\pi_{Q_t}x$ and
$Y=\nabla l$. Above $\ri F_t$, for $0<l<l_0$, set
\[
 X=\left(1+\delta\ell-\frac{l^2(1+|\nabla b|^2)}{2b^2}\right)Y-l\frac{\nabla b}b.
\]
The tangential divergence $l(1+|\nabla b|^2)/b^2$ cancels the normal derivative. Also
\[
 |X|^2=1+2\delta\ell-l^2/b^2+O_\lambda((\delta+l^2)^2),
\]
so $|X|\le\exp(C_\lambda\delta-c_\lambda l^2)$ for small $l_0,\delta$.

Above the relative interior of a codimension $j\ge2$ face $G$ of $Q_t$, choose $B_G\in\ri N_{Q_t}(G)$ and put
\[
 X=(1-Al^2)Y+l(B_G-(B_G\cdot Y)Y).
\]
Radial and spherical differentiation in the normal space give
\[
 \diver X=(j-1)/l-(j+1)Al-(j-1)B_G\cdot Y.
\]
Consider incident faces $G\subset H$ with $\dim H=\dim G+1$.
Orient the interface from the region over $H$ to that over $G$.
Up to its boundary the interface has parameters $y\in\ri G$ and
$lY\in\ri N_{Q_t}(H)$. Its unit normal $\eta$ is the outer conormal
of $G$ in $H$, so $\eta\perp\lin N_{Q_t}(H)$. Also $B_G\cdot\eta>0$,
since a short step from $\ri G$ along $-\eta$ enters $H$ and strictly
decreases the functional exposing $G$. With $X_G,X_H$ the two traces
and $j$ the codimension of $G$, the flux jump is
\[
 (X_G-X_H)\cdot\eta=
 \begin{cases}
 l\big(B_G\cdot\eta+\nabla b\cdot\eta/b\big),&j=2,\\
 lB_G\cdot\eta,&j>2 .
 \end{cases}
\]
For $j>2$ the trace from $H$ lies in $\lin N_{Q_t}(H)$. For $j=2$ the
bound on $|\nabla b|/b$ is uniform in $t$ at fixed $\lambda$. Fixed normals
allow only finitely many cones and incidences. We may therefore scale the
$B_G$ so that every jump is nonnegative for all small $|t|$. Then choose
$A>1+\max_G|B_G|^2$ and take $l_0$ sufficiently small. By the divergence
formula and orthogonality of the two components, $\diver X\ge0$ and
$|X|\le e^{-cl^2}$ over all faces of higher codimension. Intersections
of interfaces of codimension at least two contribute no surface term.

Choose a common interior origin and outer radius $R$. For $l\ge l_0$ use $X_0$
from~\eqref{eq:comparison-field} with $T$ large enough that $a/T^2<\min\{A,1/(2\max b^2)\}$ over the
columns. For small $\delta$ the outer flux $1-a(l_0/T)^2$ then exceeds the inner flux. The
distributional divergence is nonnegative.

Take a nonnegative truncated admissible $f$ and integrate by parts on
$\{l>\eta\}$, now using $\eta>0$ for the truncation radius. Truncate
also beyond the support of $f$. In the inner layer each piece is a
product of a face and a truncated normal cone. All interface terms
have the sign just established. The inner boundary over a face of
codimension $j\ge2$ has area $O(\eta^{j-1})$. Over a facet the limiting
normal component is $1+\delta\ell$, and $f=1$ near $Q_t$.
Letting $\eta$ decrease to zero yields
\begin{equation}\label{eq:flux}
 \int-\nabla f\cdot X\,dx\ge S(Q_t)+\delta\sum_F\int_{F_t}\ell(y)\,dy.
\end{equation}
For $l\ge l_0$ the integral of $|X|^{p'}$ is exponentially small in $1/\delta$. Each lower stratum
contributes $O(\delta^{j/2})$ by integrating $l^{j-1}e^{-cp'l^2}$. On facet columns set $l=\sqrt\delta
z$. Then
\[
 |X|^{p'}\to e^{\ell-z^2/(2b^2)},\qquad \int_0^\infty e^{\ell-z^2/(2b^2)}\,dz=1.
\]
Gaussian domination and facet convergence yield
\begin{equation}\label{eq:field-norm}
 \int |X|^{p'}\,dx=\sqrt\delta\,[S(Q_t)+o(1)].
\end{equation}
H\"older's inequality gives
\[
 \delta^{\delta/2}\pcap_p(Q_t)\ge
 \frac{(S(Q_t)+\delta\sum_F\int_{F_t}\ell\,dy)^{1+\delta}}{(S(Q_t)+o(1))^\delta}
 =S(Q_t)+\delta\sum_F\int_F\ell\,dy+o(\delta).
\]
We have kept $\lambda>1$ fixed throughout the lower bound. Now, as
$\lambda\downarrow1$,
\[
 \int_F\ell(y)\,dy=\lambda^{d-1}
 \int_{F/\lambda}\log\frac{c_0}{\lambda g_F(w)}\,dw
 \longrightarrow\int_F\log\frac{c_0}{g_F(w)}\,dw,
\]
since $\log g_F$ is integrable. This proves the lower bound without
any uniformity in $\lambda$.
\end{proof}
\begin{proof}[Proof of the scalar assertion of Theorem~\ref{theorem:expansion}]
By~\eqref{eq:moving}, $\LL(P_D)$ is a limit of measurable quotients.
Their uniform bound in~\eqref{eq:uniform-flat} permits dominated
convergence. Averaging and using~\eqref{eq:projection} gives
$\delta^{\delta/2}\CP(P)=J_k(P)+\delta\LL_k(P)+o_P(\delta)$.
Expanding $\delta^{-\delta/2}$ proves~\eqref{eq:scalar-expansion}.
\end{proof}

\subsection{The limit profile of the potential}
Fix $Q$ and put $m_p=|\nabla U|^p/\pcap_p(Q)$ on its exterior. Let $\Psi_\delta$ send $y+lv_F$ in a
facet column to $(F,y,l/\sqrt\delta)$ and all other exterior points to $\star$. Set
\[
 \Phi_F(y,z)=\frac{c_0}{g_F(y)}\exp\left(-\frac{z^2}{2g_F(y)^2}\right),\qquad z>0.
\]
\begin{theorem}\label{theorem:profile}
On the disjoint union of facet cylinders and $\{\star\}$,
\[
 (\Psi_\delta)_\#(m_p\,dx)\longrightarrow S(Q)^{-1}\sum_F\Phi_F(y,z)\,dy\,dz
 \quad\text{in total variation}.
\]
The point $\star$ has zero limiting mass. For every finite $Z>0$ and each $F$,
\[
 \int_F\sup_{0\le z\le Z}\left|U(y+\sqrt\delta zv_F)-\int_z^\infty\Phi_F(y,w)\,dw\right|dy\to0.
\]
\end{theorem}
\begin{proof}
Take the field $X=X_\lambda$ above and put $L_\lambda=\sum_F\int_F\ell$.
To apply~\eqref{eq:flux} to $U$, fix $p$ and truncate a minimizing sequence
to $[0,1]$. Convexity of the admissible class and uniform convexity of
$L^p$ make the gradients Cauchy. Sobolev's inequality identifies the
$L^{dp/(d-p)}$ limit with $U$ of trace one. Since $X\in L^{p'}$ the
flux converges as well.

Put $b_p=|X|^{p'}/\int |X|^{p'}$, $A(t)=\int m_p^{1-t}b_p^t$ for $0<t<1$ and $\theta=1/p'=\delta/p$.
By~\eqref{eq:moving}, \eqref{eq:flux} and~\eqref{eq:field-norm},
\[
 1\ge A(\theta)\ge\frac{\int-\nabla U\cdot X}{\pcap_p(Q)^{1/p}\|X\|_{p'}}
 \ge1-\delta\frac{\LL(Q)-L_\lambda}{S(Q)}+o_\lambda(\delta).
\]
With $A(0)=1$, convexity on $[0,1/2]$ gives
\[
 1-A(\theta)\ge2\theta(1-A(1/2))=\theta\int(\sqrt{m_p}-\sqrt{b_p})^2.
\]
By Cauchy--Schwarz,
$\limsup\|m_p-b_p\|_1\le2\sqrt{(\LL(Q)-L_\lambda)/S(Q)}$.
The change of variables and Gaussian majorant in the proof
of~\eqref{eq:field-norm} give total variation convergence of the
pushforward of $b_p\,dx$ to the stated density with $b$ in place of
$g_F$. As $\lambda\downarrow1$ these densities converge almost everywhere
and all have integral one. Scheff\'e's lemma gives $L^1$ convergence.
Since $L_\lambda\to\LL(Q)$, this proves the assertion for $m_p$.

Write $\xi=-\nabla U/|\nabla U|$, $e=X/|X|$ with arbitrary unit values at zeros, and
$B_p=m_p^{1-\theta}b_p^\theta$. The flux ratio is $\int(\xi\cdot e)B_p$, so
$\int|\xi-e|^2B_p=O_\lambda(\delta)$. Since $B_p\le(1-\theta)m_p+\theta b_p$,
$\|B_p-m_p\|_1\le1-A(\theta)+2\theta$. Thus $\int|\xi-e|^2m_p=O_\lambda(\delta)$.

For fixed $\lambda$ the field direction tends uniformly to $v_F$ on
$F\times(0,Z)$. Put $V=\sqrt\delta|\nabla U(y+\sqrt\delta zv_F)|$.
Then $V^p$ is the pushed-forward probability density times
$\delta^{\delta/2}\pcap_p(Q)$, so $V^p\to\Phi_F$ in $L^1$.
On the finite strip, $|V-\Phi_F^{1/p}|^p\le|V^p-\Phi_F|$ and domination
of $\Phi_F^{1/p}$ yield $V\to\Phi_F$ in $L^1$. Moreover,
$\int V^p|\xi-v_F|^2\to0$ while $\int V^{2-p}$ stays bounded.
Cauchy--Schwarz now gives $V\xi\cdot v_F\to\Phi_F$ in $L^1$.
Integrating the scaled normal derivative from trace one along almost
every normal proves the potential estimate.
\end{proof}

\subsection{Flat and curved parts of a boundary}
For balls, the radial potential in~\eqref{eq:ball-bound} gives
\[
 \frac{\CP(RB)}{J_k(RB)}=1+\delta|\log\delta|+O_R(\delta).
\]
For a boundary with both flat and positively curved parts, the two
areas enter the logarithmic coefficient with different weights.

\begin{proposition}\label{proposition:curvature}
For a body $Q\subset\R^d$ let $U_0$ be the union of relative interiors of flat facets and $U_+$ the
locally $C^2$ boundary points with positive sum of principal curvatures. Write $A_0,A_+$ for their
areas, $S=S(Q)$ and $L_\delta=\delta|\log\delta|$. Then
\[
 \frac{S+A_+}2\le\liminf_{\delta\downarrow0}\frac{\pcap_p(Q)-S}{L_\delta}
 \le\limsup_{\delta\downarrow0}\frac{\pcap_p(Q)-S}{L_\delta}\le S-\frac{A_0}2.
\]
If these parts cover almost all the boundary the coefficient is $A_++A_0/2$.
\end{proposition}
\begin{proof}
Set $b(y)=\min\{1,\dist(y,\partial Q\setminus U_0)\}$ on $\partial Q$. For $l=\dist(x,Q)>0$ use the
compactly supported Lipschitz test
\[
 w(x)=\left(1-\frac l{\delta+\sqrt\delta\,b(\pi_Qx)}\right)_+,
\]
extended by one on $Q$. For fixed $\delta$ and $\epsilon>0$,
$(1+\epsilon)w$ exceeds one near the compact set $Q$. Mollification
at a sufficiently small scale gives a smooth admissible function. Letting the
scale tend to zero and then $\epsilon\downarrow0$ justifies the test.
Outside the disjoint columns of the at most
countably many facets it agrees with $w_0=(1-l/\delta)_+$, and the
gradients agree almost everywhere there. Inside a column the tangential
gradient has norm at most $\sqrt\delta$ times the absolute normal
derivative. Steiner's formula yields $\int|\nabla w_0|^p=S+SL_\delta+O_Q(\delta)$ and
\[
 \int(|\nabla w|^p-|\nabla w_0|^p)\le
 \int_{U_0}\big[(1+\delta)^{p/2}(\delta+\sqrt\delta b)^{-\delta}-\delta^{-\delta}\big]\,d\HH^{d-1}.
\]
Dividing the integrand by $L_\delta$ gives a uniformly bounded function tending to $-1/2$ on $U_0$.

If $U_+=\varnothing$, the lower bound follows from~\eqref{eq:scalar-bound}.
Otherwise choose a nonzero smooth cutoff $0\le\chi\le1$ compactly
supported in $U_+$ and extend it by $\chi\circ\pi_Q$.
Set $B_\delta=\delta^{-\delta/(2p)}$ and replace~\eqref{eq:comparison-field}
on $0<l<l_0$ by
\[
 X=(1-\chi)X_0+\chi B_\delta(1-\lambda l)Y.
\]
On the support of $\chi$ we have $\diver Y=\sum_i\kappa_i/(1+l\kappa_i)$,
where the $\kappa_i$ are the principal curvatures at the nearest point.
Let $m=\min_{\supp\chi\cap\partial Q}\sum_i\kappa_i>0$ and fix
$0<\lambda<m/4$. For $l_0$ sufficiently small, $\diver Y\ge3m/4$
and $1-\lambda l\ge3/4$ there. Thus
\[
 \diver((1-\lambda l)Y)=(1-\lambda l)\diver Y-\lambda\ge m/4.
\]
The formula following~\eqref{eq:comparison-field} gives $\diver X_0\ge m/4$
on the same set after decreasing $l_0$. Since $\nabla\chi\cdot Y=0$,
the cutoff term is $O_\chi(l)$ and can be absorbed by reducing $l_0$
further. Choose also $a l_0/T^2<\lambda$. Then
$1-a(l_0/T)^2>B_\delta(1-\lambda l_0)$ for all sufficiently small
$\delta$, so the jump in the normal component at $l_0$ is nonnegative.
Convexity and $B_\delta^{p'}=\delta^{-1/2}$ give
\[
 \int|X|^{p'}\le C_\chi\sqrt\delta+C_\chi\delta^{-1/2}\int_0^{l_0}e^{-\lambda p'l}\,dl
 \le C'_\chi\sqrt\delta.
\]
The limiting flux is $S+(B_\delta-1)\int_{\partial Q}\chi\,d\HH^{d-1}$.
Apply H\"older's inequality as in Lemma~\ref{lemma:scalar}, substitute
$B_\delta-1=L_\delta/2+o(L_\delta)$ and let the cutoffs exhaust $U_+$.
\end{proof}
For $K=P+\epsilon B$ with $P$ a full-dimensional polytope and $\epsilon>0$ fixed, $K_D=P_D+\epsilon
B^d$ has flat area $S(P_D)$. Off the seams every remaining piece has a principal curvature
$1/\epsilon$. By~\eqref{eq:scalar-bound} and~\eqref{eq:projection},
\[
 \lim_{\delta\downarrow0}\frac{\CP(K)-J_k(K)}{\delta|\log\delta|}=J_k(K)-\tfrac12 J_k(P).
\]

\section{Total variation estimates and facet weight asymptotics}\label{sec:rate}

The estimate~\eqref{eq:tv-rate} depends on how much of a ridge can be
lost when one supporting plane moves. We control this loss by a
$d$-dimensional projection Jacobian. For~\eqref{eq:weight-expansion}
we estimate tangential deformations of projected facets using a
$(d-1)$-dimensional Jacobian.

\subsection{Negative moments of projection volumes}
For a fixed $m$-plane $V$, $1\le m\le d$, let $j_V(D)$ be the $m$-Jacobian of $\operatorname{pr}_D|_V$. Then
\begin{equation}\label{eq:moments}
 \int_{\Gr(n,d)}j_V(D)^{-\theta}\,dD<\infty\qquad(0<\theta<d-m+1).
\end{equation}
For $d=n$ the Jacobian is one. Otherwise fix $D$ and rotate $V$ by a uniform orthonormal frame
$e_1,\ldots,e_m$. Gram--Schmidt gives
\[
 j_V(D)=\prod_{i=1}^m X_i,\qquad X_i=|\operatorname{pr}_{E_i}e_i|,\qquad
 E_i=D\cap\operatorname{span}(e_1,\ldots,e_{i-1})^\perp .
\]
Here $E_i$ is the orthogonal complement in $D$ of the preceding projected
vectors. Conditional on the preceding vectors, $e_i$ is uniform on the
unit sphere of a space of dimension $n-i+1$. The projection has rank
$d-i+1$ almost surely. Thus $X_i^2$ has beta parameters $(d-i+1)/2,(n-d)/2$.
Its negative moment of order $\theta/2$ is finite for $\theta<d-i+1$
and depends only on the dimensions and $\theta$. Successive conditioning
proves the bound. Summing inverse powers gives the same
integrability for the minimum over finitely many $V$.

\subsection{Moving one supporting plane}
Let $rB\subset P\subset RB$. Write $\mathcal V$ for the direction spaces
of the affine hulls of all affinely independent $(d+1)$-tuples of vertices.
For generic $D$ put $Q=P_D$ and $\eta=\eta(D)=\min_{V\in\mathcal V}j_V(D)>0$.
A vertex of $Q$ outside a facet lies at distance at least $c_P\eta$ from
its plane. Indeed, joining the vertex to $d$ affinely independent vertices
of the facet gives a simplex with uniformly bounded base area and volume
at least $\eta$ times the smallest positive original $d$-volume.

Move only the plane of facet $i$, with unit normal $v_i$, outward by $t\ge0$. For $0\le t\le t_0$ with
fixed small $t_0$,
\begin{equation}\label{eq:area-loss}
 S(Q_t)\ge S(Q)+tM_Q(\{v_i\})-C_Pt^2/\eta.
\end{equation}
Consider an original ridge $F_{ij}$ and let $\alpha$ be the angle between
$v_i,v_j$. At the mean $x_0$ of the ridge vertices, every other facet has
slack at least $c'_P\eta$ since it misses some vertex. The shortest $w$
with $w\cdot v_i=t$, $w\cdot v_j=0$ has length $t/\sin\alpha$. If
$\zeta=t/(c'_P\eta\sin\alpha)<1$, then $x_0+(1-\zeta)(F_{ij}-x_0)+w$
lies in $Q_t$ on both planes, and all other inequalities are strict at
$x_0+w$. The new ridge thus has volume at least $|F_{ij}|(1-\zeta)_+^k$,
counting a missing ridge as zero. Pairing a ridge point with $v_i+v_j$
gives $\cos(\alpha/2)\ge r/R$. The weighted loss satisfies
\[
 |F_{ij}|\tan(\alpha/2)[1-(1-\zeta)_+^k]\le
 \frac{k|F_{ij}|t}{c'_P\eta(1+\cos\alpha)}\le C_Pt/\eta.
\]
On each interval of constant type, \eqref{eq:support-extrema}
and~\eqref{eq:half-angle} identify the derivative of $S(Q_t)$ with
the current weight at $v_i$. New ridges contribute nonnegatively.
If the constraint becomes redundant, the derivative vanishes and the
same bounds apply to the lost ridges. Integration over the finitely
many intervals proves~\eqref{eq:area-loss}.

\subsection{From scalar estimates to facet masses}
\begin{proof}[Proof of Theorem~\ref{theorem:selection}]
Put $\widetilde\nu_p=\delta^{\delta/2}\nu_p$, $A=\delta^{\delta/2}\pcap_p(Q)$ and
$B_t=\delta^{\delta/2}\pcap_p(Q_t)$. The inclusions $Q\subset Q_t\subset(1+t/r)Q$ give $0\le B_t-A\le
C_Pt$ and $A$ stays uniformly positive. The facet count is bounded. Subtract contact
in~\eqref{eq:capacitary-minkowski} and use Taylor's formula, \eqref{eq:uniform-flat}
and~\eqref{eq:area-loss} to obtain
\[
 \begin{aligned}
 t\widetilde\nu_p(Q,\{v_i\})&\ge I_{\widetilde\nu_p(Q)}(Q_t)-I_{\widetilde\nu_p(Q)}(Q)\\
 &\ge qA^{1-1/q}(B_t^{1/q}-A^{1/q})\ge B_t-A-C_Pt^2\\
 &\ge tM_Q(\{v_i\})-C_P(t^2/\eta+\delta).
 \end{aligned}
\]
Taking $t=c\sqrt{\eta\delta}$ with $c>0$ fixed and small balances the
two error terms. For $e_i=\widetilde\nu_p(Q,\{v_i\})-M_Q(\{v_i\})$
we obtain $e_i^-\le C_P\sqrt{\delta/\eta}$. Pairing with $h_Q$ then gives
\[
 \sum_i h_Q(v_i)e_i=qA-sS(Q)=O_P(\delta),\qquad
 r\sum_i e_i^+\le R\sum_i e_i^-+C_P\delta .
\]
Both measures are carried by the facet normals of $Q$, whose number
is uniformly bounded. Thus the sum of absolute deviations is at most
$C_P\sqrt{\delta/\eta}$. Removing the normalization costs
$O_P(\delta|\log\delta|)$ by~\eqref{eq:ball-bound}. Hence
\begin{equation}\label{eq:atomic}
 \|\nu_p(P_D)-M_{P_D}\|_{\TV}\le C_P\sqrt\delta\,\eta(D)^{-1/2}.
\end{equation}

To improve the bound to $o_D(\sqrt\delta)$, fix a generic $D$. Theorem~\ref{theorem:moving-facets} gives the
same linear correction $\delta\LL(Q)$ for $B_t$ and $A$ in the joint
limit. The two terms cancel on subtraction, so
\[
 B_t-A=S(Q_t)-S(Q)+o_Q(\delta),\qquad
 t e_i\ge -C_Qt^2-o_Q(\delta).
\]
For each fixed $\epsilon>0$, set $t=\epsilon\sqrt\delta$ and divide by
$t\sqrt\delta$ to get $\limsup_{\delta\downarrow0}e_i^-/\sqrt\delta
\le C_Q\epsilon$. Let $\epsilon\downarrow0$ and use the contact estimate
again. Thus $\|\nu_p(Q)-M_Q\|_{\TV}/\sqrt\delta\to0$ for this $D$.

After division by $\sqrt\delta$ the bound in~\eqref{eq:atomic} is
integrable by~\eqref{eq:moments} with $m=d$ and $\theta=1/2$.
From~\eqref{eq:flag-measures} and the lift norm bound $R/r$ we have
\[
 \|\rho_p(P)-\rho_*(P)\|_{\TV}+\|\lambda_p(P)-\M(P)\|_{\TV}
 \le \ck(1+R/r)\int_{\Gr(n,d)}\|\nu_p(P_D)-M_{P_D}\|_{\TV}\,dD.
\]
Divide by $\sqrt\delta$ and apply dominated convergence to obtain~\eqref{eq:tv-rate}.
The remaining assertions follow from Proposition~\ref{proposition:polytope-limits}
and the proof of Theorem~\ref{theorem:support-motion}.
\end{proof}

\subsection{Energy near the boundary}
To differentiate the correction in~\eqref{eq:moving}, we compare the
energy of the transported potential with the area of the displaced
facets. This gives a quadratic upper bound on the error under deformation.

Let $Q\subset\R^d$ be a full-dimensional polytope with at most $N$ facets and $0\in Q\subset RB^d$. For
its potential $U$ set on the exterior
\[
 d\mu=\delta^{\delta/2}|\nabla U|^p\,dx,\qquad
 \xi=-\frac{\nabla U}{|\nabla U|},\qquad l=\dist(x,Q),\qquad Y=\nabla l,
\]
choosing arbitrary unit values at zeros of the gradient. Put $\sigma_Q=\HH^{d-1}\!\restriction\partial Q$.

\begin{lemma}\label{lemma:energy}
Uniformly for $0<\delta\le1/2$,
\begin{equation}\label{eq:boundary-energy}
 \|(\pi_Q)_\#\mu-\sigma_Q\|_{\TV}+\int|\xi-Y|^2\,d\mu\le C_{d,R,N}\delta.
\end{equation}
\end{lemma}
\begin{proof}
Take $X_0$ from~\eqref{eq:comparison-field} with $T=\max(10R,1)$.
For the restriction $\psi$ of a smooth function to $\partial Q$,
$|\psi|\le1$, put $w=1\pm\psi/64$ and $W=w\circ\pi_Q$. Set
$X_w=X_0+(W-1)Y$ for $0<l<T$ and use $X_0$ farther out. Since $W$
is constant along normal rays, the coefficient of $\diver Y$ becomes
$W-at^2-at(z\cdot Y)>0$, leaving $a(d-3)t/T\ge0$. At $l=T$ the inner
flux is at most $1+1/64-a$, less than the outer flux. The distributional
divergence is therefore nonnegative.

Inside, $|X_w|^2\le(W-at^2)^2+a^2t^2/100$ so $|X_w|/W\le e^{-ct^2}$. Coarea and outer decay with
$(15/16)/(1-1/64)<1$ give
\[
 \int W(|X_w|/W)^{p'}\,dx\le C\sqrt\delta.
\]
Integrating by parts as in~\eqref{eq:flux} gives $\int_{\partial Q}w\,d\sigma_Q\le\int-\nabla U\cdot
X_w\,dx$. The flux over lower strata vanishes in the limit and strong gradient convergence permits
passage to $U$. Weighted H\"older's inequality gives
\[
 \int W\,d\mu\ge C^{-\delta}\left(\int_{\partial Q}w\,d\sigma_Q\right)^{1+\delta}
 \ge\int_{\partial Q}w\,d\sigma_Q-C'\delta.
\]
Write $\sigma=(\pi_Q)_\#\mu-\sigma_Q$. The last inequality reads
$\int(1\pm\psi/64)\,d\sigma\ge-C'\delta$. Since
$|\int 1\,d\sigma|\le C\delta$ by~\eqref{eq:uniform-flat}, testing both
signs yields $|\int\psi\,d\sigma|\le C''\delta$. Uniform approximation
on $\partial Q$ gives the first bound in~\eqref{eq:boundary-energy}.

For the second term put $b=\min(l/T,1)$, $e=X_0/|X_0|$. Then $|e-Y|\le Cb$ and
$\int(|X_0|e^{cb^2})^{p'}dx\le C\sqrt\delta$ for small $c>0$. The unit-weight flux bound and H\"older's
inequality give
\[
 \int e^{-pcb^2}(\xi\cdot e)_+^p\,d\mu\ge C^{-\delta}S(Q)^{1+\delta}\ge S(Q)-C'\delta.
\]
The second bound follows from
$1-e^{-pcb^2}(\xi\cdot e)_+^p\ge c'(b^2+|\xi-e|^2)$ and the total mass estimate.
\end{proof}

\subsection{Parallel displacements of the facets}
Let $Q_0=Q$ and suppose $Q_\tau$ has a fixed normal fan and affine support
numbers near $\tau=0$. Triangulate the boundary compatibly using the
barycentres of the vertex sets of all faces. As the vertices move affinely,
the boundary map has the form $y\mapsto y+\tau V(y)$ with $V$ continuous
and piecewise affine. Let $B_V$ be the largest norm of its tangential
derivative on a boundary simplex. Since $V\cdot u_F$ is constant on
each facet, $D_FV$ maps its tangent space into itself.

\begin{proposition}\label{proposition:deformation}
Put $R_\delta(Q)=\delta^{\delta/2}\pcap_p(Q)-S(Q)$. Dots denote derivatives at zero along $Q_\tau$. Then
\begin{equation}\label{eq:shape-limit}
 |\dot R_\delta(Q)|\le C_{d,R,N}B_V\delta,\qquad
 \lim_{\delta\downarrow0}\dot R_\delta(Q)/\delta=\dot{\LL}(Q),
\end{equation}
where
\begin{equation}\label{eq:facet-derivative}
 \dot{\LL}(Q)=\sum_F\int_F\left[
 \left(\frac{|\nabla g_F|^2}2+\log\frac{c_0}{g_F}-\frac12\right)\diver_F V
 -\nabla g_F\cdot(D_FV)\nabla g_F\right]dy.
\end{equation}
\end{proposition}
\begin{proof}
Extend $V$ to $Q$ by coning to a fixed interior point with velocity zero.
Put $Z=V\circ\pi_Q$. For $|\tau|\Lip(Z)<1$, the contraction principle
makes $I+\tau Z$ a bi-Lipschitz map onto $\R^d$. The image simplices
form the same coning of $Q_\tau$ to the fixed point, so the map takes
$Q$ onto $Q_\tau$. Transport a truncated minimizing sequence by composing
with the inverse. The resulting compactly supported Lipschitz tests
equal one near $Q_\tau$ and admit mollification. Changing variables and
using strong gradient convergence as in Theorem~\ref{theorem:profile},
we obtain, with $A=DZ$,
\begin{equation}\label{eq:transport}
 \delta^{\delta/2}\pcap_p(Q_\tau)\le\int\det(I+\tau A)|(I+\tau A)^{-T}\xi|^p\,d\mu.
\end{equation}
At zero the two sides agree. Since the support functions are affine on
both sides of zero, the Hadamard formula gives differentiability of the
left side. Its derivative therefore equals that of the right side,
$\int(\tr A-p\,\xi\cdot A\xi)\,d\mu$.

Above the relative interior of a face, $D\pi_Q$ is almost everywhere
the projection onto its tangent space. On a lower-dimensional face the
derivative of $V$ is the restriction of the common trace from incident
simplices. Hence $\|A\|\le B_V$ almost everywhere in the exterior.
Above a facet, $AY=A^TY=0$ and the tangential restriction of $A$ is
$D_FV$. Decompose $\xi=(\xi\cdot Y)Y+\xi_T$. For $|\tau|B_V\le1/2$,
\[
 |(I+\tau A)^{-T}\xi|^2
 =1-2\tau\,\xi_T\cdot A\xi_T+O_d(\tau^2 B_V^2|\xi_T|^2).
\]
Taking the power $p/2$ and multiplying by the determinant, the integrand
in~\eqref{eq:transport} becomes
\[
 \det(I+\tau A)-\tau p\,\xi\cdot A\xi+O_d(\tau^2B_V^2|\xi-Y|^2),
\]
since $|\xi_T|\le|\xi-Y|$. Over other faces the remainder is
$O_d(\tau^2B_V^2)$, and their total mass is $O(\delta)$ by
\eqref{eq:boundary-energy} because $\sigma_Q$ gives them zero mass.
Subtract the exact deformed area $\sum_F\int_F\det(I+\tau D_FV)\,dy$.
The linear and higher determinant terms integrate against $(\pi_Q)_\#\mu-\sigma_Q$ on facet interiors,
giving bounds $C|\tau|B_V\delta$ and $C\tau^2B_V^2\delta$. Since $|\xi\cdot A\xi|\le B_V|\xi-Y|^2$
there, this proves the first bound in~\eqref{eq:shape-limit} and
\begin{equation}\label{eq:quadratic}
 R_\delta(Q_\tau)\le R_\delta(Q)+\tau\dot R_\delta(Q)+C_{d,R,N}\delta\tau^2B_V^2.
\end{equation}
For fixed $Q$ and motion, choose $a_0>0$ so that the fan is unchanged
for $|\tau|\le a_0$, $a_0\Lip(Z)<1$ and $a_0B_V\le1/2$.
Then~\eqref{eq:quadratic} holds throughout this interval, which is
independent of $\delta$ but may depend on $D$ when $Q=P|D$.
By~\eqref{eq:facet-functional} and Lemma~\ref{lemma:facet} the contribution
of $F$ to $\LL$ is $\min\mathcal J_F+(\log c_0-1/2)|F|$. Pulling the
deformed functional back to $F$ gives
\[
 \mathcal J_\tau(f)=\int_F(\tfrac12\nabla f\cdot A_\tau\nabla f-j_\tau\log f)\,dy,\quad
 A_\tau=j_\tau T_\tau^{-1}T_\tau^{-T},\quad j_\tau=\det T_\tau,\quad T_\tau=I+\tau D_FV.
\]
For admissible $f=g+v$, $g=g_F$, apply~\eqref{eq:supersolution} to $f$ and $|v|$ to obtain
\[
 \int_F(\nabla g\cdot\nabla v-v/g)\,dy\ge0,\qquad
 \int_F|v|/g\,dy\le\|\nabla g\|_2\|\nabla v\|_2.
\]
The tangent inequality for $-\log$ at $g$ bounds the logarithmic
increment below by $-v/g$. The linear terms at $\tau=0$ thus have nonnegative
sum. Since $\|A_\tau-I\|_\infty+\|j_\tau-1\|_\infty\le C|\tau|B_V$,
the preceding inequalities and uniform ellipticity give
\[
 \mathcal J_\tau(f)-\mathcal J_\tau(g)\ge
 c\|\nabla v\|_2^2-C|\tau|B_V\|\nabla g\|_2\|\nabla v\|_2\ge-C\tau^2B_V^2|F|.
\]
Taking $g$ as a competitor gives $\min\mathcal J_\tau\le\mathcal J_\tau(g)$.
Thus the minimum and $\mathcal J_\tau(g)$ have the
same derivative at zero. Since $\dot j_0=\diver_F V$ and
$\dot A_0=(\diver_F V)I-D_FV-(D_FV)^T$, differentiation of the
pulled-back functional and addition of the area term
give~\eqref{eq:facet-derivative}.

To pass to the limit in the derivatives, put $r_\delta=\dot R_\delta(Q)/\delta$
and fix $0<a<a_0$. Apply~\eqref{eq:quadratic} at $a$ and $-a$,
divide by $\delta$ and use~\eqref{eq:moving} separately at the three
fixed polytopes $Q,Q_a,Q_{-a}$. We obtain
\[
 \begin{aligned}
 \frac{\LL(Q_a)-\LL(Q)}a-CaB_V^2
 &\le\liminf_{\delta\downarrow0}r_\delta
 \le\limsup_{\delta\downarrow0}r_\delta\\
 &\le\frac{\LL(Q)-\LL(Q_{-a})}a+CaB_V^2 .
 \end{aligned}
\]
Letting $a\downarrow0$ proves~\eqref{eq:shape-limit}.
\end{proof}

\subsection{Averaging the first variation}
A velocity $z$ preserves the fan of $P=P(h)$ if $P_\tau=P(h+\tau z)$
has that fan for all small $|\tau|$. Equivalently, at each vertex $v$
there is a vector $w_v$ satisfying $w_v\cdot u_i=z_i$ for every incident
facet. Indeed, the vertices then move to $v+\tau w_v$, the other
inequalities remain strict and the original cones still cover the sphere.
By Proposition~\ref{proposition:traces} these velocities form $T_P\F_0(P)$.

\begin{theorem}\label{theorem:weights}
For each fan-preserving velocity,
\begin{equation}\label{eq:averaged-derivative}
 \lim_{\delta\downarrow0}\frac{z\cdot(\delta^{\delta/2}\lambda_p(P)-\M(P))}{\delta}
 =D_z\LL_k(P)=\ck\int_{\Gr(n,d)}\left.\frac d{d\tau}\right|_{\tau=0}\LL(P_\tau|D)\,dD.
\end{equation}
For simple $P$ the expansion~\eqref{eq:weight-expansion} holds with $\nabla_h\LL_k(P)$ assigning mass
$\partial_{h_i}\LL_k(P)$ to $u_i$. Under the same simplicity assumption,
\[
 \lim_{\delta\downarrow0}\frac{\|\lambda_p(P)-\M(P)\|_{\TV}}{\delta|\log\delta|}
 =\tfrac12\|\M(P)\|_{\TV}.
\]
\end{theorem}
\begin{proof}
For almost every $D$ the facets of $P|D$ are projections of
$(d-1)$-faces $G$. This correspondence persists because the support
functions restrict to $D$ from the same fan. Between two fixed parameter
values of opposite signs, each projection is a positive Minkowski
combination of the endpoint projections. Its fan is their common
refinement, independent of the intermediate parameter.

For $L_G=\lin(G-G)$ put
\[
 \eta_1(D)=\min_{\dim G=d-1}\HH^{d-1}(\operatorname{pr}_D(L_G\cap B))/\kappa_{d-1}.
\]
The barycentric subdivision of $G$ projects to that of its image. On a common smaller interval the
original simplex volumes are bounded below and vertex speeds bounded by $C_P\|z\|_\infty$. Each
projected volume is at least $c_P\eta_1(D)$. Bounded edge lengths give a lower bound $c'_P\eta_1(D)$ for
the smallest singular value of the projected edge matrix. Thus $B_V\le C_P\|z\|_\infty/\eta_1(D)$
throughout the interval.

We used the quadratic estimate~\eqref{eq:quadratic} with $D$ fixed.
For averaging, the first-order bound in~\eqref{eq:shape-limit} suffices.
Writing $Q_\tau=P_\tau|D$, we have throughout the smaller interval
\[
 \left|\frac{d}{d\tau}\frac{R_\delta(Q_\tau)}{\delta}\right|
 +\left|\frac{d}{d\tau}\LL(Q_\tau)\right|
 \le C_P\frac{\|z\|_\infty}{\eta_1(D)} .
\]
By the mean value theorem the same bound holds for difference quotients.
It is integrable by~\eqref{eq:moments} with $m=d-1$ and $\theta=1$,
so only the first negative moment is needed. The derivatives are measurable
as limits of measurable quotients. Dominated convergence permits us to
differentiate both averages at zero and then let $\delta\downarrow0$
in the averaged derivative of $R_\delta/\delta$.

Since $\ck\int R_\delta(Q_\tau)\,dD=\delta^{\delta/2}\CP(P_\tau)-J_k(P_\tau)$,
it remains to express these derivatives in terms of facet weights.
For a fan-preserving velocity, $g_z=G_z$ on every normal cone. Pairing
with any conical splitting therefore gives the value at the input
direction. Equations~\eqref{eq:support-extrema} and~\eqref{eq:support-derivatives}
now give the left side of~\eqref{eq:averaged-derivative}.

If $P$ is simple, choose a convex neighbourhood of $h$ on which the
normal fan is fixed. The spaces $L_G$ and hence $\eta_1(D)$ are unchanged.
Shrinking the neighbourhood, we retain uniform lower bounds on the
original simplex volumes and uniform bounds on vertex speeds for
$\|z\|_\infty=1$. The preceding derivative estimate along line segments
therefore makes $h'\mapsto\LL_k(P(h'))$ locally Lipschitz.
In particular, the quotients
\[
 z\longmapsto\frac{\LL_k(P(h+tz))-\LL_k(P(h))}{t}
\]
are uniformly Lipschitz on the unit sphere of the sup norm for small
$|t|>0$. Their pointwise limit is linear by~\eqref{eq:facet-derivative}.
Applying pointwise convergence on a finite $\epsilon$-net and then letting
$\epsilon\downarrow0$ gives uniform convergence on that sphere, hence
Fr\'echet differentiability at $h$. Taking coordinate velocities
in~\eqref{eq:averaged-derivative} and using
$\delta^{-\delta/2}=1+\tfrac12\delta|\log\delta|+o(\delta)$ on the finite
support proves the weight expansion and completes the proof of
Theorem~\ref{theorem:expansion}.
\end{proof}
\Needspace{11\baselineskip}
The dilation velocity $z=h$ preserves the fan of every polytope.
By uniqueness in Lemma~\ref{lemma:facet}, $g_{aF}(ay)=ag_F(y)$ for
$a>0$. Hence
\[
 \LL_k(aP)=a^s(\LL_k(P)-J_k(P)\log a),\qquad
 \left.\frac{d}{da}\right|_{a=1}\LL_k(aP)=s\LL_k(P)-J_k(P).
\]
This agrees with the coefficient of $\delta$ obtained by applying~\eqref{eq:scalar-expansion} to
\[
 h\cdot\delta^{\delta/2}\lambda_p(P)=(s-\delta)\delta^{\delta/2}\CP(P).
\]

\Needspace{14\baselineskip}
\section*{Acknowledgements}
We thank Dongmeng Xi for his work on the variation of mixed
volumes~\cite{Xi}. We use the Alexandrov--Xi formula~\eqref{eq:Alexandrov-Xi}
in the proof of Theorem~\ref{theorem:tangential}\,(2).

Ning Zhang acknowledges support from the National Natural Science Foundation
of China (Grant No.~62535007) and Huazhong University of Science and Technology
(Grant No.~5003011074). Rubin Zhang acknowledges support from the China
Scholarship Council (CSC). Baocheng Zhu acknowledges support from the National
Natural Science Foundation of China (Grant No.~12371060) and the Science Fund
for Distinguished Young Scholars of Shaanxi Province
(Grant No.~2026JC-JCQN-005).

\Needspace{6\baselineskip}
\section*{Declaration of AI use}
The authors used ChatGPT (OpenAI) to assist with language editing, manuscript-wide review, and preliminary checks of mathematical arguments. The authors subsequently reviewed and revised the content as necessary and take full responsibility for the final manuscript.

\Needspace{12\baselineskip}

\end{document}